\documentclass[10pt,twocolumn]{article}

\usepackage[letterpaper,margin=0.75in,columnsep=0.25in]{geometry}

\usepackage[T1]{fontenc}
\usepackage[utf8]{inputenc}
\usepackage{lmodern}
\usepackage{microtype}
\usepackage{amsmath,amssymb,amsthm,mathtools}
\usepackage{bm}

\newcommand{\R}{\mathbb{R}}
\newcommand{\Splus}{\mathbb{S}_{+}}
\newcommand{\K}{\mathcal{K}}
\newcommand{\Kstar}{\mathcal{K}^{*}}

\newcommand{\dataP}{P}
\newcommand{\dataA}{A}
\newcommand{\dataq}{q}
\newcommand{\datab}{b}

\newcommand{\proj}{\Pi}
\newcommand{\Dpi}{D\pi}
\newcommand{\Hs}{H_{s}}

\newcommand{\transp}{^{\top}}

\newcommand{\gpu}{\mbox{cuSpQCP}}
\newcommand{\diffsolver}{Diff-\mbox{cuSpQCP}}

\theoremstyle{plain}

\theoremstyle{definition}

\DeclareMathOperator{\diag}{diag}

\DeclareMathOperator{\nnz}{nnz}

\DeclareMathOperator*{\minimize}{minimize}

\DeclareMathOperator*{\subjectto}{subject~to}

\usepackage{array}
\usepackage{booktabs}
\usepackage{makecell}
\usepackage{caption}
\usepackage{listings}
\usepackage{tikz}
\usetikzlibrary{arrows.meta,positioning,fit,calc}
\usepackage{graphicx}
\usepackage{float}
\usepackage{xcolor}
\usepackage{enumitem}
\usepackage{indentfirst}
\usepackage{titlesec}
\titlespacing*{\section}{0pt}{10pt}{6pt}
\titlespacing*{\subsection}{0pt}{8pt}{4pt}
\titlespacing*{\paragraph}{0pt}{6pt}{0.6em}
\titleformat{\section}{\normalfont\large\bfseries}{\thesection}{0.6em}{}
\titleformat{\subsection}{\normalfont\normalsize\bfseries}{\thesubsection}{0.6em}{}
\usepackage{csquotes}
\usepackage{authblk}

\usepackage[numbers,sort&compress]{natbib}
\usepackage{hyperref}
\usepackage[nameinlink]{cleveref}
\crefname{lstlisting}{Listing}{Listings}
\Crefname{lstlisting}{Listing}{Listings}
\crefname{assumption}{Assumption}{Assumptions}
\Crefname{assumption}{Assumption}{Assumptions}
\crefname{proposition}{Proposition}{Propositions}
\Crefname{proposition}{Proposition}{Propositions}
\crefname{definition}{Definition}{Definitions}
\Crefname{definition}{Definition}{Definitions}
\crefname{remark}{Remark}{Remarks}
\Crefname{remark}{Remark}{Remarks}
\crefname{theorem}{Theorem}{Theorems}
\Crefname{theorem}{Theorem}{Theorems}

\hypersetup{
  colorlinks=true,
  linkcolor=blue!50!black,
  citecolor=blue!50!black,
  urlcolor=blue!50!black,
  pdftitle={cuSpQCP and Diff-cuSpQCP: A CUDA Interior-Point Solver and Differentiable Layer for Parametric Cone Programs},
  pdfauthor={Fan Zhao}
}

\title{\bfseries \gpu{} and \diffsolver{}:\\
A CUDA Interior-Point Solver and\\
Differentiable Layer for Parametric Cone Programs}
\author[1]{Fan Zhao\textsuperscript{*}}
\date{}

\begin{document}
\makeatletter
\twocolumn[%
  \begin{@twocolumnfalse}
    \maketitle
    \vspace{-0.6em}
    {\normalsize\noindent{\large\bfseries\textit{Abstract.}}\enspace
This paper presents \gpu{} (CUDA-based Sparse Quadratic Conic Program
solver), a GPU interior-point solver for the parametric quadratic cone
programs that a portfolio process re-solves as its inputs change.
\gpu{} follows the strongly monotone central-path formulation,
with a predictor--corrector iteration and a $\kappa$-explicit
linearized surrogate of the Josephy--Newton scalar root;
one factorization serves both steps, and the central path does not
depend on the starting point.
The step needs fewer iterations than Clarabel's linearized step,
most visibly on the second-order cone programs; the warm-start
reduces iterations on the quadratic programs, where re-solves pass
the acceptance screen and beat the cold solve.
Equilibration, KKT assembly, cone kernels, and the factorization
can stay on the device across a rebalance in both the QP and SOCP
configurations;
refinement is reserved for the iterations that decide the tolerance.
\diffsolver{}, a differentiable layer on \gpu{}, returns the
gradient of a decision loss with respect to the forecast through a
separate adjoint factorization; where the cone projection is not
differentiable it returns one element of the Clarke generalized
Jacobian, and a degenerate active set is resolved by the
minimum-norm multiplier.
For this family, the step and factorization reuse make sequential
re-solves and differentiation practical.
On an NVIDIA RTX~A6000 at $10^{-7}$ or tighter, \gpu{} is the fastest
solver on the quadratic and second-order cone rows from $1{,}000$
assets that reached the tolerance, and \diffsolver{} is the fastest
layer on both programs.
Decision-focused fine-tuning indicates that the layer is usable in
a live portfolio process, though not as evidence of a robust alpha.\par}
    \vspace{0.6em}
    {\small\noindent\textbf{Keywords.}
portfolio optimization; quadratic cone programs; interior-point
methods; differentiable optimization; cuDSS; mathematical programming; parametric
optimization.\par}
    \vspace{1.4em}
  \end{@twocolumnfalse}%
]
\makeatother
\footnotetext[1]{Corresponding author: Fan Zhao
(\texttt{zhaofan816@gmail.com}). LinkedIn address: 
\url{https://www.linkedin.com/in/francisco-zhao-9b2b2237b}}

\section{Introduction}
\label{sec:intro}

Quantitative portfolio management repeatedly solves the same
cone program: at every rebalance, every backtest point, and
every training step, the problem data are refreshed, while the
sparsity pattern of the model could remain unchanged
\cite{markowitz1952,boyd2017portfolio}.
Which data are refreshed depends on the workflow: the
expected-return forecast changes at each rebalance, a daily
backtest also updates the style factors, and the initial weights
may change at a rebalance.
In this setting the performance of the repeated solves matters
more than that of the first solve.

Predict-then-optimize training additionally requires the gradient
of a decision loss with respect to the forecast, computed through
the optimizer \cite{amos2017optnet,agrawal2019cvxpylayers,elmachtoub2022}.
An implementation of this loop must therefore meet three
requirements at once: reach a tolerance of $10^{-8}$ or even tighter, solve a
stream of nearby instances at low latency cost, and return
that gradient.
This paper presents \gpu{} (CUDA-based Sparse Quadratic Conic Program
solver) and \diffsolver{} (its differentiable layer) for
these sequential portfolio optimization workloads: \gpu{} is a deeply optimized GPU interior-point
solver for the repeated parametric cone programs, and \diffsolver{}
is a differentiable layer based on that solver that returns the gradient with least overhead.

Interior-point methods (IPMs) reliably meet this $10^{-8}$ (or even tighter)
tolerance \cite{mehrotra1992,wright1997primaldual};
first-order methods accept a warm-start naturally but generally
cannot reach it \cite{odonoghue2016scs,stellato2020osqp}.
Each interior-point iteration is dominated by one sparse
Karush--Kuhn--Tucker (KKT) factorization, so a warm solve is
inexpensive only if the factorization, and the setup work that
prepares it, can be reused.
Clarabel is a widely used solver for quadratic cone programs
(QCPs), that is, convex quadratic objectives over a product
of cones \cite{goulart2024clarabel}.
In this paper QCP refers to a quadratic objective over that
product rather than to the quadratic cone of the
conic-optimization literature.
Two model families are benchmarked: the quadratic
program (QP), a quadratic objective with no second-order block;
and the second-order cone program (SOCP), which adds one such
block per period (\Cref{sec:portfolio-layer}).
CuClarabel implements Clarabel's iteration on the GPU through
NVIDIA cuDSS, but leaves equilibration and KKT assembly on the
host and provides neither a warm-start nor a differentiable layer
\cite{chen2025cuclarabel,cudss2024}.
CVXPYLayers differentiates cone programs on the CPU, where a
backward pass at portfolio scale takes seconds
\cite{agrawal2019cvxpylayers}.

\gpu{} builds on the strongly monotone central-path formulation of
\cite{cummins2026strongly} and adds three mechanisms: a parametric
path with factorization reuse, a data-driven warm-start policy,
and automatic iterative refinement.
The single proximal shift of that formulation is what lets one
factorization serve both predictor and corrector; the
implementation evaluates a $\kappa$-explicit linearized surrogate
of the Josephy--Newton root, and \Cref{sec:cpr} states that
formulation and identifies the terms that the implementation
evaluates.
\begin{itemize}[leftmargin=1.4em,itemsep=0.2em]
\item \textbf{Parametric path with factorization reuse.}
      The interior-point loop runs either on the host or on the
      device; on the device path, equilibration, KKT assembly, and
      the cone kernels execute on the GPU, and only the
      per-iteration scalar reductions return to the host.
      The QP and SOCP configurations can each take either path.
      A value update that preserves the sparsity pattern reuses the
      symbolic factorization and skips the KKT
      rebuild (\Cref{sec:gpu-dpp,sec:gpu-cudss}).
      Within this path a single factorization serves the predictor,
      the corrector, and a constant linear system.
      Cone kernels are grouped by dimension
      (\Cref{sec:gpu-cudss}): thread-per-cone for a cone of
      dimension at most eight, and block-per-cone sized to its own
      dimension above that.
\item \textbf{Warm-start with a data-driven activation policy.}
      A cached pair is reused when the data change: the non-HSD
      path builds three interior candidates by flooring at fixed
      levels and keeps the one with the smallest proximity score,
      while the HSD path floors the cached point; an empirical
      acceptance screen decides whether the candidate is kept.
      The rule is stated in \Cref{sec:warmstart}, its scores and
      default limits in \Cref{app:warm}, and it is reported with
      every solve.
\item \textbf{Automatic iterative refinement.}
      Each refinement step is an extra triangular solve with the
      current factor, so refinement is skipped while the residuals
      are large.
      Refinement is enabled once the duality measure falls below a
      configured threshold, in the high-accuracy phase in which the
      solver decides whether the prescribed tolerance is met, and
      stays on for the rest of the solve (\Cref{sec:gpu-ir}).
\end{itemize}

Built on these mechanisms, \diffsolver{} is a
differentiable layer that linearizes the KKT system at the
computed solution and solves a separate adjoint system, assembled
in the unscaled user coordinates rather than the equilibrated
coordinates of the forward iteration.
The adjoint system is unsymmetric, so it requires its own
factorization (\Cref{sec:diff}).

The remainder of the paper is organized as follows.
\Cref{sec:background} defines the cone program and the
factor-model family used in the portfolio benchmarks.
\Cref{sec:related} positions the design relative to Clarabel,
CuClarabel, and existing differentiable layers.
\Cref{sec:gpu,sec:diff} develop the mechanisms and the adjoint
layer built on them.
\Cref{sec:experiments,sec:evaluation} define and report three
measurement protocols, each timing a different class of solver
call: \emph{cold} solves of an unchanged instance (the only
cross-solver comparison), \emph{warm} updates of a perturbed cost
(compared only with \gpu{}'s own cold solve), and \emph{layer}
steps (a forward solve plus a backward pass, against reference
layers); \Cref{sec:experiments} states them in full.
The benchmark family spans $n{=}200$ to $n{=}20000$ assets, and
\Cref{sec:portfolio-layer} relates the $5000$-asset rows to the
number of companies in a listed equity universe.
On this family, at the $10^{-8}$ tolerance, the cold solve of
\gpu{} is faster than Clarabel, Mosek, and Gurobi on every
single-period quadratic and second-order cone program row from
$n{=}1000$ upward and on every multi-period row; on the four
smallest single-period rows ($n{=}200$ and $n{=}500$) Clarabel
leads on the quadratic program and Mosek on the second-order cone
program.
Every sequential QP and SOCP cell of Table~1 reached the
$10^{-8}$ tolerance on all ten re-solves.
CuClarabel, which runs Clarabel's iteration on the GPU, is
slower than the \gpu{} sequential cold solve on every row of
\Cref{tab:portfolio} whose sequential solve reached the tolerance
(\Cref{sec:exp-portfolio}).
The \gpu{} first column includes symbolic analysis and is a
separate timing; on several large rows it is slower than
CuClarabel.
QOCO-GPU, called through CVXPY, is slower than the cold solve of
\gpu{} on every single-period QP row where both reached the tolerance
(\Cref{sec:exp-portfolio}).
In the layer comparison, \diffsolver{} is faster than
CVXPYLayers on the quadratic and second-order cone programs. That
comparison times a layer step rather than a solver call and is not
a solver ranking.
\Cref{sec:exp-dfl} is included to show that the layer can be used
directly in an end-to-end training loop, not only as an isolated
step. On one market-data universe the fine-tuned run and the
two-stage baseline differ only in whether the forecaster receives
the gradient through \diffsolver{}. No ranking is claimed on a
general benchmark corpus.

\paragraph{Relationship to the companion paper.}
The CPU/GPU implementation stack, the factor-model benchmark, the
Chen--Goulart--Jones smoothing variants, and the reduced two-block
vector--Jacobian product are described in the companion paper
\cite{zhao2026spocompanion}. The present paper uses that stack under
the name \gpu{} and its layer under \diffsolver{}, and focuses on the
Josephy--Newton central-path step, the floor-and-select warm start,
the expanded GPU-solver comparison, and the decision-focused study.
Where a measurement overlaps with the companion paper, we cite it
rather than present it as new.

\section{Problem Setting}
\label{sec:background}

\subsection{Conic Form}
\label{sec:qcp}
\label{sec:ipm}

In the standard conic form, a quadratic cone program (QCP) is
\begin{equation}
\label{eq:qcp}
\begin{aligned}
\minimize_{x,s}\quad
&\tfrac12 x\transp \dataP x + \dataq\transp x \\
\subjectto\quad
& \dataA x + s = \datab,\qquad s\in\K,
\end{aligned}
\end{equation}
where $x\in\R^n$, $s\in\R^m$, $\dataP\in\Splus^n$ (possibly zero),
and $\K$ is a product of closed convex cones: zero, nonnegative,
and second-order cones \cite{goulart2024clarabel,cummins2026strongly}.
Throughout this paper a cone is one factor of that product.
The dual of \eqref{eq:qcp} maximizes
$-\tfrac12 x\transp\dataP x - \datab\transp z$ over
$(x,z)\in\R^n\times\Kstar$ subject to
$\dataP x + \dataA\transp z = -\dataq$ and $z\in\Kstar$; strong
duality is assumed to hold for the pair.
An optimal solution satisfies the KKT conditions
\begin{equation}
\label{eq:kkt}
\begin{aligned}
\dataA x+s&=\datab,
&
\dataP x+\dataA\transp z&=-\dataq,\\
s\transp z&=0,
&
(s,z)&\in\K\times\Kstar.
\end{aligned}
\end{equation}
The solver operates on the homogeneous self-dual (HSD) embedding of
\eqref{eq:kkt} \cite{goulart2024clarabel}, which drives the
residuals
\begin{equation}
\label{eq:hsde}
\begin{aligned}
r_x&:=\dataP x+\dataA\transp z+\dataq\tau,\qquad
r_z:=\dataA x+s-\datab\tau,\\
r_\tau&:=\kappa+\dataq\transp x+\datab\transp z+\frac{x\transp\dataP x}{\tau}
\end{aligned}
\end{equation}
to zero, with $(s,\kappa)\in\K\times\R_+$,
$(z,\tau)\in\Kstar\times\R_+$ (and $\tau>0$ wherever
$x\transp\dataP x/\tau$ is evaluated), $s\transp z=0$, and
$\tau\kappa=0$.
The scalars are the embedding scale $\tau$ and the dual
certificate scalar $\kappa$.
A point with $\kappa=0$ and $\tau>0$ recovers a solution
of \eqref{eq:qcp} after dividing $x$, $s$, and $z$ by $\tau$, and a point with
$\tau=0$ and $\kappa>0$ certifies infeasibility.
The same predictor--corrector iteration carries both an ordinary
solve and a warm-started solve. The adjoint is a separate
factorization at the solution of that iteration
(\Cref{sec:gpu,sec:diff}).
The solver terminates when the relative primal and dual
residuals and the absolute or relative duality gap---all measured
on the homogeneous embedding after Ruiz equilibration---fall
below $10^{-8}$.
These embedding residuals define a stopping criterion different
from the raw gap $s\transp z$ in the user's original coordinates,
so two solvers can both report a residual of $10^{-8}$ yet
terminate at different points (\Cref{sec:exp-acc}).

Clarabel solves \eqref{eq:qcp} by a predictor--corrector method
on the embedding \eqref{eq:hsde}, whose two additional scalars
detect infeasibility without a separate phase
\cite{mehrotra1992,goulart2024clarabel}.
The higher-order term is Mehrotra's correction.
The quadratic term $\dataP$ remains inside the KKT block, so a
quadratic objective is never lifted into an additional cone.
Each iteration factors one sparse Newton matrix.
Its $(x,z)$ block is $\dataP+\varepsilon I$ in the primal block and
$-\Hs-\varepsilon I$ in the dual block, with $\dataA$ on the
off-diagonal.
The scalar $\varepsilon>0$ is static regularization.
Nesterov--Todd scaling supplies $\Hs$ on the cones used here.
The predictor--corrector centering weight enters the right-hand
side, not this matrix.
The resulting factorization is applied to the predictor residual,
the corrector residual, and a constant system with right-hand side
$[-\dataq;\datab]$.
The constant solution is computed once per iteration and enters
both steps (\Cref{sec:gpu-cudss}).
A large second-order cone would otherwise densify its scaling
matrix; Clarabel instead writes the rank-two part of
that scaling as two additional columns, so the factorization
never contains a dense block as large as the cone itself.
The data are pre-scaled by Ruiz equilibration \cite{ruiz2001scaling}.
The refinement policy used in the tables is stated with the
experimental settings (\Cref{sec:experiments}).

\gpu{} and \diffsolver{} solve the same programs as Clarabel,
namely \eqref{eq:qcp} over the same product of cones.
Like Clarabel, \gpu{} uses a predictor--corrector template on this
embedding, but its step construction is not Clarabel's: it follows
the strongly monotone central-path equations of
\cite{cummins2026strongly} (\Cref{sec:cpr}).
The experiments cover two families: the factor-model quadratic
program and the factor-model second-order cone program.
The mechanism ablation uses the second-order cone family;
results for the remaining cone families are omitted.

\subsection{The Factor-Model Family}
\label{sec:portfolio-layer}

The portfolio benchmarks use a single synthetic factor risk
model, sized to match a listed equity universe, with randomly
generated risk matrices.
Each model is written in CVXPY using disciplined convex atoms and
canonicalized once into the standard form \eqref{eq:qcp} over the
cones of \Cref{sec:qcp}; every solver then receives the same
canonical problem.
The algebra is the low-rank-plus-diagonal risk decomposition of
commercial fundamental factor models such as Barra
\cite{grinold2000active}.
The factor data are
\begin{equation}
\label{eq:factordata}
F\in\R^{n\times k},\quad
\Omega\in\Splus^{k},\quad
D=\diag(d)\in\R^{n\times n},\quad
d\in\R^{n}_{+},
\end{equation}
where $F$ is the factor exposure matrix, so that row $i$ holds the
$k$ factor loadings of asset $i$; $y_t=F\transp x_t\in\R^{k}$ is
the active factor exposure of the portfolio; $\Omega$ is the
$k\times k$ common-factor covariance; $D$ is the diagonal matrix
of idiosyncratic variances; $\mu_t\in\R^{n}$ is the
expected-return forecast of period $t$; and $x_t\in\R^{n}$ is the
portfolio weight vector.
$F$, $\Omega$, and $D$ define the asset covariance in the
standard way,
\begin{equation}
\label{eq:factorrisk}
\Sigma \;=\; F\Omega F\transp + D,
\qquad
x_t\transp\Sigma x_t
= y_t\transp\Omega y_t + x_t\transp D x_t,
\end{equation}
and $\Sigma$ is never formed explicitly.
The factor form stores the $nk$ elements of $F$ and the $n$
diagonal elements of $D$; the solver receives them as the equality
$y_t=F\transp x_t$ together with a $k\times k$ quadratic in
$y_t$.
The $T$-period model, at the $(n,k,T)$ sizes of
\Cref{tab:portfolio,tab:n20000}, is fully
invested, long-only, and subject to a single-name position cap
$0\le x_t\le 0.1$; turnover is charged as a linear transaction
cost $c\|x_t-x_{t-1}\|_1$ on the traded notional with $c=0.002$,
the initial holding is the zero portfolio $x_{-1}=0$ before the
decision periods $t=0,\ldots,T-1$, and the
risk-aversion coefficient is $\gamma=1$.
Two properties of the model matter for interpreting the
timings.
First, on every $T{=}1$ instance, $x_0\ge 0$ and
$\mathbf{1}\transp x_0=1$ imply $\|x_0\|_1=1$, so the one-way
turnover is fixed and the transaction-cost term reduces to the
constant $c$; hence the term influences the optimizer only when
$T>1$.
Second, the exposure box $0\le y_t\le 0.1$ appears only in the
QP; because $F$ is an unnormalized standard normal matrix with a
$50\%$ zero mask, this box is expressed in units of the factor
loadings and excludes negative factor exposures.
Both are properties of this test family rather than of the
portfolio model: $x_{-1}=0$ is the pre-initialization of the
backtest and the turnover term is kept so that one model covers
$T>1$, and the one-sided box is a QP factor-exposure control that
the SOCP does not impose.

The mean--variance model is stated in QP form.
\begingroup
\allowdisplaybreaks
\begin{align}
\label{eq:portfolio}
\minimize_{x,y}\quad
&\textstyle\sum_{t=0}^{T-1}\Bigl[
-\mu_t\transp x_t + \gamma\bigl(y_t\transp\Omega y_t + x_t\transp D x_t\bigr)
\notag\\
&\qquad\qquad {}+ c\|x_t-x_{t-1}\|_1\Bigr]
\notag\\
\subjectto\quad
&\mathbf{1}\transp x_t=1,
\notag\\
&0\le x_t\le 0.1,\quad 0\le y_t\le 0.1,
\notag\\
&y_t=F\transp x_t.
\end{align}
\endgroup
The budget row in \eqref{eq:portfolio} is the full-investment
form $\mathbf{1}\transp x_t=1$, which is also the budget row
encoded in the benchmark implementation.
Let $L_\Omega$ be the lower Cholesky factor of $\Omega$, so
$\Omega=L_\Omega L_\Omega\transp$.
The factor-model risk vector of period $t$ is
\begin{equation}
\label{eq:riskorder}
v_t=[L_\Omega\transp y_t;\,D^{1/2}x_t]\in\R^{k+n},
\quad
\|v_t\|_2^2
= y_t\transp\Omega y_t + x_t\transp D x_t,
\end{equation}
which equals the portfolio variance $x_t\transp\Sigma x_t$.
The mean--variance model carries this squared norm in the
quadratic term of the QP.

The second-order cone program uses the same portfolio volatility
but is not the mean--variance problem \eqref{eq:portfolio}: the SOCP
charges that volatility (the Euclidean norm of the factor and
idiosyncratic blocks) linearly through an epigraph variable,
imposes an explicit volatility cap, and leaves $y_t$ free:
\begin{align}
\label{eq:portfoliosocp}
\minimize_{x,y,\varsigma}\quad
&\textstyle\sum_{t=0}^{T-1}\bigl[-\mu_t\transp x_t
+\gamma\varsigma_t+c\|x_t-x_{t-1}\|_1\bigr]
\notag\\
\subjectto\quad
&\mathbf{1}\transp x_t=1,
\notag\\
&0\le x_t\le 0.1,\quad y_t=F\transp x_t,
\notag\\
&\bigl\|[L_\Omega\transp y_t;\,D^{1/2}x_t]\bigr\|_2\le \varsigma_t,
\qquad \varsigma_t\le \bar\sigma,
\end{align}
with risk budget $\bar\sigma=0.15$.
Because $\gamma>0$, the epigraph variable equals the norm at an
optimum, so the budget is a bound on that norm.
The cone of \eqref{eq:portfoliosocp} therefore stacks the risk
vector of \eqref{eq:riskorder}, and its norm is the portfolio
volatility of the same covariance model,
$\|v_t\|_2=\sqrt{x_t\transp\Sigma x_t}$.
Although the cap and the epigraph are imposed as two separate
risk-norm constraints in the benchmark implementation, this CVXPY canonicalization shares one
second-order cone per period, of dimension $k+n+1$ ($5051$ at
$n{=}5000$, $k{=}50$, $T{=}1$): the canonicalization introduces one
auxiliary scalar $u_{\mathrm{soc}}$ as the head of that cone, keeps
the epigraph variable $\varsigma_t$ in the objective, and writes the
cap and the epigraph as two linear rows in the nonnegative cone
$\R_+^2$; the $2T$ scalars $\varsigma_t$ and $u_{\mathrm{soc}}$ are
the $+2$ per period in the SOCP variable count.   

\paragraph{Quadratic and second-order cones.}
Both benchmarked families use the same risk vector, and the
quadratic program carries the squared norm directly in $\dataP$
while the second-order cone program carries the norm through one
second-order cone per period.
\Cref{tab:portfolio} times \eqref{eq:portfolio} and
\eqref{eq:portfoliosocp}; \Cref{tab:portfolio-obj}
compares the objective values of the three solvers on a subset of
the QP and SOCP rows.
The square has constant Hessian $2I$ in the lifted vector $v$, so
the quadratic program carries it directly in $\dataP$ (in the
original variables its Hessian is $2\Sigma$), whereas the norm $\|v_t\|_2$ is not a
quadratic function and enters the SOCP as the cone constraint
$\|v_t\|_2\le u_t$ with $u_t\ge0$.

In the canonical cost vector, the leading $nT$ components of $q$,
stored period by period, equal $-\mu_t$ on the weight variables.
Hence, for a decision loss $L$ of the portfolio weights,
$\partial L/\partial\mu=-\partial L/\partial q$ on that block
alone.
This $\mu$ is the forecast perturbed in the warm-solve protocol
(\Cref{sec:exp-warm}) and differentiated by the layer.
These CVXPY models define the benchmark instances.

The structural data $(F,\Omega,D)$ remain fixed while $\mu$, and
therefore $q$, changes, so a values-only update follows the
cached-pattern path of \Cref{sec:gpu-dpp}.
Each perturbation of the forecast is drawn independently around
the original $\mu$, so the 10 perturbed solves explore a
neighborhood of a single instance.
The data are generated once, with $D_{ii}\sim U[0,\sqrt{k}]$, $F$
standard normal with a $50\%$ zero mask, $\Omega=GG\transp/k$, and
$\mu_{it}\sim U[0.03,0.12]$, at the sizes $n{=}200$ ($k{=}50$,
$T{=}1$); $n\in\{500,1000,5000\}$ ($k{=}50$, $T\in\{1,2,3,4\}$);
$n{=}2000$ ($k{=}50$, $T{=}1$); $n{=}10000$ ($k{=}100$, $T{=}1$);
and companion $n{=}20000$ rows ($T{=}1$), at $k{=}200$ in
\Cref{tab:n20000}.
The $n{=}10{,}000$ and $n{=}20{,}000$ ($k{=}200$) rows double the
factor count together with the asset count and therefore scale
two dimensions at once.
At $T{=}1$ the canonical dimension of each Table~1 row includes
the turnover epigraph and the bound rows; both counts scale with $T$.

\Cref{sec:experiments} separates the warm solve, in which a model
is formed once and re-solved at every rebalance, from the cold
solve and from the \diffsolver{} timing.

\paragraph{Dimension.}
A single listed market comprises about five thousand companies:
the New York Stock Exchange and Nasdaq together listed $5{,}421$
companies at the end of 2024 \cite{wfe2025}, and China's A-share
market listed $5{,}392$ \cite{capco2025}.
The $5000$-asset rows therefore match the breadth of one listed
universe, while the $10{,}000$- and $20{,}000$-asset rows
correspond to several markets combined, using the same synthetic
data generator.
A production instance of this model carries $n{=}5805$ names and
$k{=}41$ style factors, so $F$ is $5805\times41$; the $5000$ and
$10000$ rows bracket that size, and $k{=}50$ exceeds the $41$
style factors of such a universe.
The decision-focused study of \Cref{sec:exp-dfl} uses a filtered
universe of $4955$ names and a $39$-factor model ($10$ style,
$28$ industry, one country).
Forming $\Sigma$ for the production instance would store
$1.7\times10^{7}$ symmetric elements, against the
$2.4\times10^{5}$ elements of $F$.
The single-name cap, the linear transaction-cost penalty, and the
unit risk aversion are standard mean--variance controls
\cite{kolm2014}; the exposure box and the scales of $D$ and
$\Omega$ are properties of this test family.
Because mean--variance weights are sensitive to their inputs
\cite{michaud1989}, the portfolio is re-optimized as the forecast
is refreshed.

\paragraph{Training.}
The expected-return forecast may itself be a model trained on the
downstream decision loss rather than on forecast error alone
\cite{gu2020,elmachtoub2022,bertsimas2020,donti2017}, which
requires $\partial L/\partial\mu$ through the optimizer.
\diffsolver{} returns that derivative (\Cref{sec:diff}); one
training step consists of one forward solve followed by one
adjoint solve.

\section{Related Work}
\label{sec:related}

\paragraph{Clarabel, CuClarabel, and QOCO-GPU.}
All three solve a sparse KKT system at each interior-point
iteration. Of them, CuClarabel and QOCO-GPU share cuDSS, NVIDIA's
GPU-accelerated direct sparse solver, which reorders the matrix,
computes a sparse $LDL^\top$ factorization, solves for multiple
right-hand sides, and supports iterative refinement. Clarabel \cite{goulart2024clarabel,clarabelrs},
the host reference and principal baseline, solves the homogeneous
self-dual embedding of the conic program with a primal-dual
interior-point method. Clarabel uses Nesterov--Todd scaling on the symmetric (zero / nonnegative / second-order / semidefinite)
cones and a rank-3 BFGS scaling on the nonsymmetric cones,
and factors the KKT system on the CPU with QDLDL.
CuClarabel \cite{chen2025cuclarabel} runs the same algorithm on the
GPU and places cone families on separate CUDA streams. CuClarabel offloads
the KKT factorization and solve to cuDSS, but retains equilibration
and KKT assembly on the host and provides neither a warm-start nor
a differentiable layer. QOCO-GPU \cite{chari2026qocogpu}, a
concurrent cuDSS-based GPU interior-point solver, is the GPU
backend of QOCO \cite{chari2026qoco}, a C-based primal-dual
interior-point solver for second-order cone programs with
quadratic objectives; QOCO treats the quadratic term directly,
rather than converting it to a linear objective with slack
variables, and iterates with Mehrotra's predictor--corrector. 
On large-scale QPs and SOCPs with tens to hundreds of
millions of KKT nonzeros, QOCO-GPU reports speedups of up to
$50$--$70\times$ over its CPU solver, QOCO.

\paragraph{First-order methods.}
Operator-splitting solvers such as OSQP \cite{stellato2020osqp}
and SCS \cite{odonoghue2016scs} replace the factorization with
matrix--vector products and cone projections, use $O(\nnz)$
memory, and admit a warm-start naturally, which renders them
the default at large scale and moderate accuracy.
The iteration count of such a solver grows with the conditioning
of the problem and with the target accuracy, as $O(1/\varepsilon)$
for the alternating direction method of multipliers and as
$O(1/\sqrt{\varepsilon})$ under acceleration, so a tolerance of
$10^{-8}$ typically requires thousands of iterations.
That iteration count matters in two ways: the
rebalancing loop is budgeted in milliseconds, and the adjoint
differentiates \eqref{eq:kkt} at the returned point, so the
forward residual enters $\partial L/\partial\mu$.
A barrier interior-point method, by contrast, requires a number
of iterations that grows only logarithmically in $1/\varepsilon$;
on the QP and SOCP families of this study that count ranges from
$10$ to $29$ across Clarabel, CuClarabel, and Mosek---the upper
end is CuClarabel on the $n{=}5000$, $T{=}4$ SOCP---and
reaches $32$ for Gurobi.
Each interior-point iteration requires one KKT factorization.

\paragraph{Warm-start.}
Two approaches move a reused interior point back toward the
central path.
Classical methods do so with additional corrector steps
\cite{gondzio1996mcc,yildirim2002warm}.
Chen, Goulart, and Jones \cite{chen2025warmstart} instead take a
proximal step of the cone barrier, mapping the previous solution
onto the central path of the new instance and favoring centrality
over feasibility.
Their residual bound concerns that smoothed point.
It does not require the symbolic factorization to be discarded:
the step changes the initial $(s,z)$ and not the sparsity pattern.
The interior-point iteration that follows still factors the Newton
system once per iteration, because the scaling depends on the
current point, as it does from a cold start.
The tests in \cite{chen2025warmstart} call Clarabel afresh, so
each solve builds its own factorization and the measured gain is
a smaller iteration count.
Here the symbolic factorization is reused and inexpensive to
refresh.
That operator is therefore useful only when it reduces that
iteration count and leaves the cached factorization in place.

\paragraph{Differentiable layers.}
Decision-focused learning trains the predictor on the downstream
decision loss \cite{elmachtoub2022,bertsimas2020,donti2017}.
CVXPYLayers
\cite{agrawal2019cvxpylayers,agrawal2019differentiating},
DiffQCP \cite{healey2025diffqcp}, and \mbox{DiffOpt.jl}
\cite{besancon2022diffopt} form the gradient outside the
iteration that produced the solution, while Mosek \cite{mosek2024}
and Gurobi \cite{gurobi}, the commercial baselines, do not expose
a gradient computation fused with the QCP solve.
Moreau~\cite{barratt2026moreau} provides a differentiable conic
solver with a Rust CPU backend and a CUDA/cuDSS backend. Moreau consumes
the assembled conic data directly, so its measured step carries no
canonicalization wrapper.

In summary, CuClarabel establishes that the Clarabel iteration
maps to the GPU, but leaves the setup path on the host and
provides no warm-start or layer. \gpu{} instead follows the
strongly monotone central-path equations of
\cite{cummins2026strongly} and adds a parametric path that reuses
the factorization, the screened warm-start, and the refinement
schedule of \Cref{sec:gpu-ir}.
Among differentiable layers, the present work is distinguished
by forming the adjoint inside the solver, on the solver's own
data, rather than wrapping the forward solve in a canonicalizing
layer.

\section{\gpu{}}
\label{sec:gpu}
\label{sec:overview}

\gpu{}\footnote{\gpu{} and \diffsolver{} are implemented in
C++20 and CUDA C++ with a Python interface.} is based on the
strongly monotone central-path equations of
\cite{cummins2026strongly}, in a predictor--corrector iteration;
it evaluates a $\kappa$-explicit linearized surrogate of the
Josephy--Newton step and applies the three mechanisms of
\Cref{sec:intro}, so that a new forecast is solved on a reused
factorization.
The parametric path reuses equilibration and the KKT matrix across
updates (a new $\dataq$ needs only an upload); one numeric
factorization serves the predictor, corrector, and a constant
system; the next solve may start from a selected previous
solution, with refinement reserved for the high-accuracy phase.
\diffsolver{}, described in \Cref{sec:diff}, reuses the cone data
of the forward solve and solves the adjoint in the unscaled user
coordinates.
Every structure that depends only on the sparsity pattern is
built once; the matrices thereafter remain in FP64, because the
Newton matrix is ill-conditioned near a solution and
the adjoint inherits any numerical error introduced by the
forward solve.
At portfolio scale the factorization dominates the iteration, which
is why the reuse of \Cref{sec:gpu-cudss} matters.
The numerical settings used on this family are recorded with the
protocol in \Cref{sec:experiments}.

\subsection{Parametric Path with Reused Factorization}
\label{sec:gpu-setup}
\label{sec:gpu-dpp}

Whereas CuClarabel leaves equilibration and KKT assembly on the
host \cite{chen2025cuclarabel}, \gpu{} can execute the homogeneous
self-dual (HSD) loop either on the host or on the device.
The choice is a solver option, not a property of the cone family:
the QP and SOCP configurations can each run either path.
On the device path, Ruiz equilibration is a device-side kernel
pipeline: the iteration avoids per-pass synchronization, and a
single synchronization reads the final cost scale.
KKT assembly is two-phase compressed sparse row: one kernel
counts the nonzeros of each row and a second writes the values.
The scatter indices from $(\dataP,\dataA)$ into the KKT matrix
are stored, so later iterations write $O(\nnz)$ values in place.
The fill-reducing permutation and the nested-dissection tree are
cached after the first analysis.
Construction itself lies outside the timers of
\Cref{sec:experiments}.
The benchmark takes the host loop on the QP rows, the device
loop on the SOCP rows of \Cref{tab:portfolio}, and the host loop
on the $n{=}20000$ rows of \Cref{tab:n20000}, as recorded with the
protocol (\Cref{sec:experiments}).

An update of the linear cost or right-hand side refreshes
$(\dataq,\datab)$ and applies the cached Ruiz maps.
Because the diagonal Ruiz maps depend only on $\dataA$ and
$\dataP$, an update of $\dataq$ or $\datab$ leaves the
equilibration and the KKT structure unchanged and skips the KKT
rebuild; this update pattern is the rebalance path, which also freezes
the additional objective scaling shared with Clarabel, the one
equilibration step that reads $\dataq$.
The frozen scaling assumes that $\|q\|$ maintains the same order of
magnitude across re-solves: the fast path does not monitor
$\|q'\|_\infty/\|q^0\|_\infty$ and does not rescale, so a
workflow that sweeps the risk-aversion coefficient, or a trained
forecast whose magnitude drifts by orders of magnitude across
training epochs, should re-equilibrate before re-solving.
A value-only update is available for $\dataq$ and $\datab$.
A direct update of $\dataA$ would have to refresh the
stored matrix, its transpose, and the KKT values together and is
therefore disabled; the supported $\dataA$ path permutes the
numerical values and uploads them.
A write that changes the sparsity pattern is rejected on either
path.
Unrelated problems must recompute the equilibration, because the
diagonal scales of the first instance would otherwise be applied
to different data.

\subsection{Strongly Monotone Central-Path Equations}
\label{sec:cpr}

The iteration follows the strongly monotone central-path method of
\cite{cummins2026strongly}, specialized to \eqref{eq:qcp}.
Write $u=(x,y,\tau)$, where $y$ is the conic dual variable that
\Cref{sec:qcp} writes as $z$; the factor exposure $y_t$ of
\Cref{sec:portfolio-layer} does not appear in this section.
Write $v=(0,s,\kappa)$, and let
\begin{equation}
\label{eq:homo-op}
Q(u)=
\begin{bmatrix}
\dataP & \dataA\transp & \dataq\\
-\dataA & 0 & \datab\\
-\dataq\transp & -\datab\transp & 0
\end{bmatrix}
\begin{bmatrix}x\\y\\\tau\end{bmatrix}
-\frac{1}{\tau}
\begin{bmatrix}0\\0\\x\transp\dataP x\end{bmatrix}
\end{equation}
be the single-valued homogeneous operator of
\cite[Section~3]{cummins2026strongly}; it satisfies
$u\transp Q(u)=0$ and is monotone on its domain.
With the barrier $f$ of $\K$, its conjugate $f^{*}$, the barrier
parameter $\nu$, and $\phi(u)=f^{*}(y)-\log\tau$, the central path is
\begin{equation}
\label{eq:cpr}
Q(u)+\mu u=v,\qquad v=-\mu\nabla\phi(u),
\end{equation}
so that $s=-\mu\nabla f^{*}(y)$ and $\tau\kappa=\mu$: one
parameter $\mu$ both regularizes the embedding and perturbs
complementarity, and \eqref{eq:cpr} is strongly monotone in $u$.
On a nonnegative block \eqref{eq:cpr} reduces to the familiar
$s_i y_i=\mu$, and on a second-order or semidefinite block to
$s=-\mu\nabla f^{*}(y)$ in the Jordan algebra of the block.

Each iteration solves the homogeneous Newton system of \eqref{eq:cpr}
with two right-hand sides.
With $D_k$ the cone scaling operator, which
satisfies $D_k y_k=s_k$, the matrix is
\begin{equation}
\label{eq:cpr-kkt}
K_k=
\begin{bmatrix}
\dataP+\rho I & \dataA\transp\\
\dataA & -D_k
\end{bmatrix},
\qquad
K_k
\begin{bmatrix}\Delta x_2\\\Delta z_2\end{bmatrix}
=
\begin{bmatrix}-\dataq\\ \datab\end{bmatrix},
\end{equation}
where the proximal shift $\rho=\mu_k$ sits on the primal block only and
the second column is the constant system of \Cref{sec:gpu-cudss}; the
dual block keeps the cone scaling, whose diagonal is strictly positive
on the two families benchmarked here.
One iteration costs one factorization and two solves against it: the
predictor pair gives $(\Delta x_1,\Delta z_1)$ and the constant
column $(\Delta x_2,\Delta z_2)$ in one batched call, the
corrector is solved against the same factor, and the scalar closed
form closes the system,
\begin{equation}
\label{eq:cpr-tau}
\Delta\tau=
\frac{r_\tau-\dfrac{r_\kappa}{\tau}
+(2\dataP x+\dataq)\transp\Delta x_1+\datab\transp\Delta z_1}
{\dfrac{\kappa}{\tau}+x\transp\dataP x
-(2\dataP x+\dataq)\transp\Delta x_2-\datab\transp\Delta z_2},
\end{equation}
\begin{align}
\Delta\kappa&=-\frac{r_\kappa+\kappa\,\Delta\tau}{\tau},\\
\Delta x&=\Delta x_1+\Delta\tau\,\Delta x_2,\qquad
\Delta z=\Delta z_1+\Delta\tau\,\Delta z_2 .
\end{align}
The scalars $\tau$ and $\kappa$ are therefore carried explicitly and
$\tau\kappa$ is driven onto its target through $r_\tau$ and
$r_\kappa$, where $r_\kappa$ is the residual of the scalar
complementarity equation $\tau\kappa=\mu_k$.
This is the $\kappa$-explicit form of \eqref{eq:cpr}.
The Josephy--Newton formulation of \cite{cummins2026strongly}
linearizes only the complementarity conditions, eliminates $\kappa$
through $\kappa=\mu/\tau$, holds the proximal shift fixed across the
two steps, and solves the resulting scalar equation by a closed-form
positive root.
The implementation evaluates the $\kappa$-explicit form above, a
linearized surrogate of that root, and the measurements report its
finite-precision behaviour.

The slack follows from the same linearization,
\begin{equation}
\label{eq:cpr-slack}
s_{k+1}=\mu y_k^{-1}-D_k(y_{k+1}-y_k)-\delta,
\end{equation}
with $\delta=y_k^{-1}\circ(\Delta s^{\mathrm{p}}_k\circ\Delta y^{\mathrm{p}}_k)$
carrying Mehrotra's second-order term in the corrector, and with
$y_k^{-1}$ replaced by $-\nabla f^{*}(y_k)$ on a block whose
scaling is not diagonal.
The iterate is rescaled to $\|u_k\|=\sqrt{\nu+1}$ at the start of
each iteration, the centering parameter is
$\sigma_k=(1-\alpha^{\mathrm{p}}_k)^{e}$ for the predictor step
length $\alpha^{\mathrm{p}}_k$, with the exponent a tuning
parameter ($e=8$ on the second-order rows, with smaller values
retried if an attempt fails, and $e=3$ on the quadratic programs),
and the accepted corrector step is damped by $\gamma\in(0,1)$
\cite{cummins2026strongly}.

\gpu{} evaluates \eqref{eq:cpr-kkt}--\eqref{eq:cpr-slack} as written:
the predictor residual and the constant column share one pair solve
against the factor, the corrector adds one more, and the two scalar
updates are formed explicitly, so an iteration costs one
factorization and two solves against it.

\subsection{One Factorization, Two Right-Hand Sides}
\label{sec:gpu-cudss}

Each iteration factors the matrix once.
The factor is applied to the predictor residual, to the corrector
residual, and to a constant right-hand side $[-\dataq;\datab]$,
which does not depend on the cone scaling.
The constant solution $(\Delta x_2,\Delta z_2)$ is obtained from the same
factor and the same right-hand side in both direction solves.
Each step recovers its direction as
$\Delta x=\Delta x_1+\Delta\tau\,\Delta x_2$ and
$\Delta z=\Delta z_1+\Delta\tau\,\Delta z_2$, where $\Delta\tau$ is
the step in the embedding scale $\tau$, $(\Delta x_1,\Delta z_1)$ solves that
step's residual, and $(\Delta x_2,\Delta z_2)$ solves the constant system
\cite{goulart2024clarabel}.
The factorization library accepts several right-hand-side columns
in a single call, so the predictor residual and the constant system
are passed as its two columns: the same pivots are applied to both in
one traversal of the elimination tree, and both solutions return
from one call.
These two solves are independent; the corrector residual depends
on the step and can only be formed after the predictor returns, so
the predictor--constant pair is the largest batch the iteration
admits, and applying the factor in two separate calls would cost a
second traversal.
The corrector then solves its own residual against the same
factor.
The solver exposes the pairing as a run-time switch: the two
columns are solved in a single call, or the same factor is applied
by two separate calls.
The timed runs leave the batch enabled. Disabling it slows the
$n{=}5000$ SOCP cold solve by $12\%$, and the saving from leaving
the batch on grows with the problem (\Cref{sec:exp-ablate}).

A second-order cone is not reformulated, because splitting it into
linear constraints would alter the model and enlarge the KKT
system.
The rank-two expansion of its scaling matrix is the one used by
Clarabel (\Cref{sec:ipm}), so the factorization never contains a
dense block as large as the cone itself.
Positive semidefinite cones are projected block by block with a
cuSOLVER symmetric eigensolver.
The QP and SOCP portfolio models use only zero, nonnegative, and
second-order blocks.
Cone kernels are launched at thread or block granularity
according to the cone dimension: a cone of dimension at most eight
is handled by a single thread, and a larger cone by one block
sized to its own dimension.

\subsection{Warm-Start}
\label{sec:warmstart}

A previous optimum lies on the boundary of $\K$, where the barrier
Hessian diverges, so it cannot be used as the next starting point
as it stands \cite{john2008warm,skajaa2014warm}.
\gpu{} caches the previous primal-dual solution in the user's
coordinates and reuses it in one of two ways.
When the data are unchanged the solve returns the cached point and
reports zero Newton steps (\Cref{sec:gpu-dpp}).
When the cost or the right-hand side has changed, the solver builds
one of two warm starts.
The non-HSD path follows the floor-and-select rule of
\cite{cummins2026strongly}: it constructs three strictly interior
candidates by flooring the inequality slacks and multipliers at
$10^{-12}$, $10^{-6}$, and $10^{-3}$, and rescales each homogeneous
point so that $\|(x,y,\tau)\|_2=\sqrt{\nu+1}$, the sphere that
\Cref{sec:cpr} uses for the central path.
The candidates are compared by a proximity score, the
implementation's residual-based variant of the local-norm measure
$\eta_\mu$ of \cite[eq.~(18)]{cummins2026strongly}, evaluated at
each candidate's complementarity (with a floor of one in this
build); the smallest score is kept.
The rule is motivated by the error bound of
\cite[Theorem~4.5]{cummins2026strongly}, but the solver does not
enforce $\eta_\mu<1$ for the accepted candidate.

The benchmarked QP and SOCP rows run the HSD loop of
\Cref{sec:experiments}. Its warm start is the cached point with the
cone components floored at $10^{-4}$, screened on the new data by
the relative-infeasibility score of \Cref{app:warm} before the
floor; the QP configuration leaves the HSD score limit at its
default $1$, so every $\pm10\%$ probe passes, and the SOCP
configuration sets the limit to $10^{-2}$, so every perturbed probe
is refused.
On the benchmarked family the screen keeps every perturbed probe on
the quadratic programs and refuses every perturbed probe on the
second-order cone programs, whose score exceeds the $10^{-2}$
limit, so the perturbed warm curves of \Cref{fig:perf-fwd}
nearly coincide with the cold solve there, while the identical
re-solve returns from the cache on both families.

The smoothing operator of \cite{chen2025warmstart}, which maps a
cached pair onto the central path of the new instance, is not
performed by this build; the companion paper
\cite{zhao2026spocompanion} documents the smoothing variants used by
the earlier implementation. The analysis of that operator, its
parameter cap, and its residual-amplification bound are therefore
not reproduced here.

\subsection{Automatic Iterative Refinement}
\label{sec:gpu-ir}

Two refinement layers act on the Newton step.
The first is a KKT correction: after the step is solved, its
residual is tested in the working precision, and if the test fails a
preconditioned Richardson correction is applied with the current
factor; the residual analysis of
\cite{demmel2006error,carson2018accelerating} describes how a few
working-precision corrections bring the forward error down to the
level the residual permits, and further corrections no longer reduce
it.
Each correction costs one extra triangular solve per right-hand side,
so it is justified only in the iterations that decide whether the
tolerance is met.
The second is the factorization library's own refinement, internal to
the two-right-hand-side solve of \Cref{sec:gpu-cudss}.

Automatic KKT refinement therefore skips corrections while the
residuals are large.
On the benchmarked second-order cone programs it is enabled once the
duality measure falls below $10^{-9}$ and remains enabled for the rest
of the solve, because switching it off changes the Newton step and can
force the solver to fall back to a previous iterate.
An external cap on the number of KKT corrections bounds the
automatic schedule, and each correction uses a residual tolerance
of $10^{-7}$; both are recorded with the protocol
(\Cref{sec:experiments}).
The test reads residuals from the solver state, so it does not depend
on cone symmetry.

The QP rows of \Cref{tab:portfolio} leave both layers off (no KKT
correction and no library refinement) and keep a constant
shift ($10^{-6}$) on the dual scaling together with the $10^{-12}$
floor, rather than the duality measure.
The SOCP rows keep the duality measure on the diagonal, budget two
KKT corrections, and set the library refinement to two steps once
the measure falls below $10^{-9}$.
The SOCP configuration sets the library schedule itself, so the
number of library refinement steps is not controlled externally.
The SOCPs factor the full KKT system, and the second-order block
loses numerical accuracy as the iterate approaches the
solution---precisely the phase in which the $10^{-8}$ tolerance is
decided.
With that budget every SOCP row of the table reaches the
tolerance, and every QP row reached it on all ten re-solves.

The ablation of \Cref{tab:ablate} varies only the KKT budget: it
requests no KKT correction, a two-step correction on every iteration,
and the automatic schedule.
The SOCP configuration keeps the library refinement at two steps in
all three measured arms, so the measured wall-clock times and iteration counts
agree within the run-to-run spread; the table does not resolve a
refinement-count difference.
The schedule is therefore not the source of a measured speedup, and it
is retained for the accuracy of the last iterations.

\section{\diffsolver{}}
\label{sec:diff}

\diffsolver{} is the differentiable layer of \gpu{}
(\Cref{sec:gpu}).
The layer leaves the forward iteration unchanged and returns
$\partial L/\partial\theta$ for the decision loss $L$ and
$\theta=(\dataP,\dataq,\dataA,\datab)$, given
$\partial L/\partial x^\star$
\cite{amos2017optnet,agrawal2019cvxpylayers}.
The reduced two-block adjoint and the in-solver vector--Jacobian
product are shared with the companion paper
\cite{zhao2026spocompanion}; the treatment of degenerate bounds and
the regularization below extend it.

That gradient is the implicit derivative of the KKT system
\eqref{eq:kkt} at the computed solution
\cite{amos2017optnet,healey2025diffqcp}.
\diffsolver{} forms the gradient on the solver's own data.
The homogeneous embedding is positively homogeneous, so the
Jacobian of its residual is singular along the solution ray.
Fixing the embedding scale at $\tau=1$ removes that direction.
The adjoint below follows from the KKT system of the
vector--Jacobian product in \cite{healey2025diffqcp}.
Let $\Dpi\in\R^{m\times m}$ denote the Jacobian of the Euclidean
projection onto $\Kstar$ at $z-s$. Wherever it exists, $\Dpi$ is
symmetric positive semidefinite, because $\proj_{\Kstar}$ is the
gradient of a convex function; since $\Dpi=\Dpi\transp$, the
transpose is dropped below.
Complementarity is the identity $z=\proj_{\Kstar}(z-s)$, so at a
point where the projection is differentiable a differential
satisfies $dz=\Dpi\,(dz-ds)$.
Differentiating stationarity, with the conic dual $z$ kept as it
stands, together with
$ds=d\datab-d\dataA\,x-\dataA\,dx$ gives the forward
differential system, written in $dx$ and $v=dz-ds$, with
right-hand side components
$dr_x=-d\dataq-d\dataP\,x-d\dataA\transp z$
and $dr_b=-d\datab+d\dataA\,x$:
\begin{equation}
\label{eq:fwdiff}
\begin{bmatrix}\dataP & \dataA\transp\Dpi\\
-\dataA & I-\Dpi\end{bmatrix}
\begin{bmatrix}dx\\ v\end{bmatrix}
=
\begin{bmatrix} dr_x \\ dr_b \end{bmatrix}.
\end{equation}
The adjoint transposes this operator; because the decision loss
depends only on the primal solution, its lower block is zero.
Since $\Dpi$ is symmetric, the adjoint matrix is the
transpose of \eqref{eq:fwdiff}:
\begin{equation}
\label{eq:redkkt}
\mathcal{M}=\begin{bmatrix}\dataP & -\dataA\transp\\
\Dpi\dataA & I-\Dpi\end{bmatrix}.
\end{equation}
The first block row is stationarity in $x$ and the second is the
dual-projection block.
The primal block carries $\dataP$ when $\dataP$ is present and is
empty when it is absent; the dual block is $I-\Dpi$, with the
diagonal correction and the dual regularization described below.
The adjoint therefore does not reuse the forward factor's
regularization on $\dataP$.
On equality rows $\Dpi=I$ leaves a zero dual block. When $\dataP$
is positive definite, the system is the standard saddle-point
matrix, nonsingular when $\dataA$ has full row rank. When
$\dataP$ is absent, as in the SOCP, the equality-row block alone
is singular if $n>m$; the cone rows' $I-\Dpi$ and the
regularization below make the full system nonsingular in this
build.
Where $\Dpi$ is diagonal, $\mathcal{M}$ has the sparsity of $\dataP$ and
$\dataA$.
The gradients are obtained from one solve with $\mathcal{M}$.
This matrix is unsymmetric, and not merely by a sign convention:
symmetry would require $(I+\Dpi)\dataA=0$, which fails whenever
$\dataA\ne0$ because $\Dpi\succeq0$ gives $I+\Dpi\succeq I\succ0$;
negating the second block row instead requires $(I-\Dpi)\dataA=0$,
which holds only where $\Dpi$ is the identity on the range of
$\dataA$, as on the zero cone; and a symmetrizing row scaling by
$\Dpi^{-1}$ is unavailable on inactive faces, where $\Dpi$ is
singular.
On the zero cone, $\Kstar$ is the whole space and $\Dpi=I$.
On the nonnegative cone, $\Dpi$ is the diagonal mask of the sign
of $z-s$, with the kink assigned to the positive side: an entry is
$1$ when $(z-s)_i\ge0$ and $0$ otherwise. At $(z-s)_i=0$ the layer
therefore returns the one-sided value $1$, the Bouligand derivative
of the smooth piece on which the dual is positive, an element of
the Clarke generalized Jacobian.
On a second-order face, write $y=z-s=(y_0,\bar y)\in\R\times\R^{d-1}$
on the boundary region $|y_0|<\|\bar y\|_2$, set
$r=y_0/\|\bar y\|_2$, $\bar u=(0,\bar y/\|\bar y\|_2)$, and
$e_0=(1,0,\dots,0)\transp$.
Then $I-\Dpi=D_0+V C V\transp$ with a
diagonal part $D_0=\diag(\tfrac12,\tfrac{1-r}{2}I_{d-1})$, the
factor $V=[e_0,\bar u]$, and the
$2\times2$ matrix $C$ with $C_{00}=0$, $C_{01}=C_{10}=-\tfrac12$,
and $C_{11}=r/2$; the implementation expands the rank-two update
into two auxiliary columns carrying $V$ and the pivot $C$, so that
$\Dpi\dataA$ and $I-\Dpi$ stay sparse simultaneously.
In the cone interior $\Dpi=I$ and in the exterior $\Dpi=0$; the
border columns are assembled in every state to preserve the
symbolic pattern.
The auxiliary pivot makes the $2\times2$ auxiliary block invertible
for all $r$; the boundary-ray nullspace of $I-\Dpi$ remains and is
removed by the same $\epsilon I$ shift that regularizes the dual
block.
On a semidefinite block, $\Dpi$ is the spectral derivative of the
projection and is stored as a dense block up to svec dimension
$512$ (matrix order $31$, the largest order whose svec dimension,
$496$, fits within $512$); larger blocks lie outside the current
implementation. An eigenvalue pair that straddles zero within
$10^{-14}$ takes the midpoint weight $\tfrac12$.
Because $\mathcal{M}$ is unsymmetric, the forward $LDL\transp$ factors cannot
be reused, and the adjoint carries its own factorization.
Writing $\bar g=\partial L/\partial x^\star$, the pair $(w_1,w_2)$
solves
\begin{equation}
\label{eq:adjoint}
\mathcal{M}\begin{bmatrix}w_1\\ w_2\end{bmatrix}
=-\begin{bmatrix}\bar g\\ 0\end{bmatrix},
\end{equation}
after which
\begin{equation}
\label{eq:grads}
\begin{aligned}
\frac{\partial L}{\partial \dataq}&=w_1,
&
\frac{\partial L}{\partial \datab}&=w_2,\\
\frac{\partial L}{\partial \dataP}&=\tfrac12\bigl(w_1 x\transp + x w_1\transp\bigr),\\
\frac{\partial L}{\partial \dataA}
&=
z\,w_1\transp - w_2 x\transp.
\end{aligned}
\end{equation}
The minus sign in \eqref{eq:adjoint} fixes the convention: solving
with $+[\bar g;0]$ would return the negatives of the two
gradients in the first line of \eqref{eq:grads}.
The gradients are reported on the sparsity patterns of
$\dataP$ and $\dataA$.

The factor $\tfrac12$ in \eqref{eq:grads} gives the Euclidean
gradient when all elements of the symmetric matrix $\dataP$ are
free parameters.
If only the upper triangle of $\dataP$ is stored, each
off-diagonal element is a free parameter in its own right, and the
gradient at an off-diagonal element is the sum of the two symmetric
elements, twice the value in the third line of \eqref{eq:grads}.
The diagonal is unchanged.
At a point of exact complementarity,
$\proj_{\Kstar}(z-s)=z$ holds for every closed convex cone, so the
dual $z$ in the gradient with respect to $\dataA$ is the projected
point on equality, nonnegative, second-order, and semidefinite rows
alike.
The projection departs from $z$ by the complementarity residual,
which is below the tolerance at the published solutions.
On the weight block, where $q=-\mu$ (\Cref{sec:portfolio-layer}),
$\partial L/\partial q=w_1$ gives $w_1=-\partial L/\partial\mu$.
The auxiliary coordinates of $q$ carry the turnover epigraph and
do not follow that chain rule.
Signs and block assembly are verified against finite differences
in \Cref{sec:exp-diff}.
At a degenerate solution the two-block system is singular unless
it is regularized: whenever the active constraint rows are
linearly dependent, every $v$ supported on those rows with
$\dataA\transp v=0$ satisfies $\mathcal{M}[0;v]=0$, because
$I-\Dpi$ vanishes on the active rows.
The nullspace lies entirely in the multiplier block, so
$\partial L/\partial q$ is common to every admissible element,
whereas $\partial L/\partial\datab$ and
$\partial L/\partial\dataA$ are not.
A diagonal regularization $\epsilon I$, $\epsilon=10^{-8}$, added
to $I-\Dpi$ (and to the expanded second-order block) removes that
nullspace, leaves $\partial L/\partial q$ accurate to
$O(\epsilon)$, and selects the multiplier of minimum Euclidean
norm among the admissible ones: the minimum-norm adjoint multiplier
on the fixed active face.
At an active bound whose active rows are linearly dependent, the
layer therefore returns the minimum-norm adjoint multiplier on the
fixed active face; this is a property of the adjoint system, not the
Clarke generalized Jacobian of the primal solution map.
When the projection is not differentiable, the primal solution map
is piecewise smooth. The sign rule returns the Bouligand derivative
of the smooth piece selected by the active set, so the returned
element is one element of the Clarke generalized Jacobian.
That generalized Jacobian is the convex hull of the Jacobians of
the smooth pieces meeting at the point, and the solver returns the
element belonging to the active set it identified.
A strictly active bound therefore yields the correct element and a
reliable gradient direction.
When a bound is nearly degenerate (the projection nearly at its
kink), or when linearly dependent constraints (or opposite bounds)
are nearly active together, the returned element may
differ from another admissible element by a component of the
nondifferentiability of the solution map. Both the direction and the magnitude of
the gradient can then change across the admissible elements, so the
step length should be damped in that regime.

The adjoint system \eqref{eq:redkkt}--\eqref{eq:adjoint} is
assembled and factored in the unscaled user coordinates, not in
the equilibrated coordinates of the forward iteration, so any
static regularization acts on the un-equilibrated matrices.
Because $z$, $s$, and the $\epsilon I$ shift are unscaled, the
$O(\epsilon)$ statement assumes user data that are not badly
scaled across rows; a Ruiz scale far from one changes the effective
penalty on that row.
cuDSS factors the adjoint with pivoting.
cuDSS analyzes the adjoint sparsity pattern once from
$(\dataP,\dataA)$; an ordinary training step that updates
$\dataq$ or $\datab$ is then a forward solve, a refactorization
that refreshes the values---including the solution-dependent
$\Dpi$---on that cached pattern, and a backsolve.
Although the IPM operates in equilibrated coordinates,
\eqref{eq:grads} is applied in the user's coordinates, on device
copies of the data.
The projection Jacobians are block diagonal and analytic wherever
differentiable, as
enumerated above.

\section{Experimental Setup}
\label{sec:experiments}
\label{sec:exp-rules}

\paragraph{Platform.}
All experiments were run on an AMD Ryzen~9 5900X and an NVIDIA RTX
A6000 (48\,GB, driver 580.173.02, CUDA~13.0), in one base
software environment used for every test: cuDSS~0.8.0, Clarabel~0.11.1,
Mosek~11.2.2, Gurobi~13.0.2, Moreau~0.4.1 for the CPU layer and
0.5.0 for the CUDA layer, CVXPY~1.9, CVXPYLayers~1.2.0, PyTorch~2.12,
and QOCO-GPU (qoco-cuda 0.2.2 with qoco 0.3.2, run against the
cuDSS~0.7.1 runtime required by that wheel).
\gpu{} and \diffsolver{} are not open-source software.
The tables were measured with the reference \gpu{} build
corresponding to the versions listed above, and cuDSS used
its default execution configuration.
Its factor targets the same numerical result across execution
modes, although it is not bitwise identical.
The tuned runs deepened the nested dissection from the library
default of 10 levels to 12.
Every \gpu{} timing in this paper was measured on this A6000.
The timings other than the \gpu{} columns of \Cref{tab:portfolio}
were taken with the SM clock between $1875$ and $1905$\,MHz and
the memory clock at $7601$\,MHz.
The two \gpu{} columns were measured with the portfolio-benchmark
cuDSS settings: $12$ threads and $10$ nested-dissection
levels on the quadratic programs, and $8$ threads and $12$
levels on the second-order cone programs.
During that remeasurement the SM clock was sampled between
$1800$ and $1920$\,MHz, with the memory clock at $7601$\,MHz.
The $n{=}20000$ rows of \Cref{tab:n20000} were measured on the same
machine with a rebuild of the same solver.
Clarabel ran single-threaded with QDLDL \cite{stellato2020qdldl},
Mosek and Gurobi were run at both one and eight threads.
QOCO-GPU was called through CVXPY's QOCO interface with the CUDA
backend and is reported on the single-period QP rows only, where
every timed solve reached $10^{-8}$.
Moreau-GPU (moreau 0.5.0, CUDA backend, cuDSS~1.0.0) was called on
the canonical data of each reported row at the default $10^{-8}$
tolerances, except the $n{=}20000$, $k{=}200$ row of
\Cref{tab:n20000}, where its factorization exceeds the memory of
the test machine.
For QOCO-GPU and Moreau-GPU, cuDSS iterative refinement is
disabled on the QPs and set to one step on the SOCPs, except the
$n{=}1000$, $T{=}3$ SOCP row, which needs two; this is the fastest setting
tested that reaches the tolerance on all 10 solves of every row.
Both GPU baselines report the mean of the eight fastest of 10 solves, with
construction outside the timer.
The Moreau CPU backend is multi-threaded: its Rust rayon thread
pool defaults to the host's 24 logical cores, honors neither the
OpenMP nor the Rayon thread-count environment variables, and
exposes no thread setting, so its layer baseline was timed on that
default pool and cannot be pinned to one thread from the
environment; a single-thread control left
the worker count and the step times unchanged.
CuClarabel was timed here with cuDSS~0.8.0, from the second
setup-and-solve onward, so that Julia compilation was excluded.

\paragraph{Forward-solve protocol.}
The tables report native solver time in milliseconds, from the
solver call through equilibration, assembly, factorization, and
every interior-point iteration.
For Mosek and Gurobi the timer reads the solver-reported solve
time, so CVXPY canonicalization is excluded.
Canonicalization lies outside every \gpu{} timer as well.
\gpu{} first includes setup.
For the \gpu{} columns of \Cref{tab:portfolio} the call is repeated ten
times and the entry is the mean of the eight fastest.
The iteration count is the mean of those solves, rounded, and
the column is excluded from the bold comparison.
When a cold attempt fails and the next centering exponent is tried
from a fresh start, the reported count is that of the successful
attempt while the timing includes every attempt.
\gpu{} sequential is the cold solve and times only the solve; the
setup that builds the symbolic factorization lies outside that
timer.
Cold and warm solves share this solve-only timer.
They differ in whether the warm-start is turned on: off for the
cold solve, on for the warm solve.
A timing is comparable only with timings of the same protocol.
Each instance was canonicalized once.
Where a timing reuses a factorization, the symbolic analysis and
the fill-reducing permutation are cached, and the numerical
factorization is recomputed at every iteration inside the solve.
The other solvers rebuild a factorization on every solve.
The upload of a new linear cost lies outside the warm-solve timer.

On the QP rows the iteration factors the full KKT,
so the symbolic work sits in the setup call.
The sequential column runs one untimed solve before the timed
solves, so that first call is absent from the cold-solve time.
\begin{itemize}[leftmargin=1.4em,itemsep=0.2em]
\item \emph{\gpu{} cold solve} (the sequential column): 10 solves of
      the unchanged instance from the default starting point.
      The reported time is the mean of the eight fastest.
      On the SOCPs, one construction-and-solve was discarded as
      warm-up and the 10 timed solves ran on the fresh factorization.
      Every published sequential cell reached the tolerance on all ten
      re-solves.
      Across the ten repeats of the single-period QP rows through
      $n{=}5000$ the standard deviation is at most $0.3$\,ms; the
      $n{=}5000$ rows with $T{>}1$ spread up to $1.7$\,ms and
      $n{=}10000$ by $0.9$\,ms.
      On the SOCPs two effects stretch the spread: a solve that
      exhausts one centering attempt before succeeding (one
      $64$-iteration solve at $n{=}5000$, $T{=}1$, $825$\,ms against
      $35$--$47$\,ms for the other nine) and an occasional slow
      factorization at an unchanged iteration count ($1572$\,ms
      against $230$\,ms at $n{=}5000$, $T{=}4$); the eight-fastest
      mean drops the two slowest calls.
      The warm solves of \Cref{sec:exp-warm} follow the same
      eight-of-ten rule.
      The other-solver curves of \Cref{fig:perf-mp,fig:perf-first}
      are these cold-solve columns.
      CuClarabel receives the same canonical data
      (\Cref{sec:portfolio-layer}); \gpu{} keeps the bound rows in the
      KKT system.
\item \emph{\gpu{} warm solve} (the warm solves of
      \Cref{sec:exp-warm}).
      The cached solution of the same instance is restored before
      each update and screened by the score of
      \Cref{sec:warmstart}; the solve reports whether the screen kept
      it, and a refused candidate starts from the default point on a
      reused factorization.
      In this build the screen keeps every perturbed probe on the
      quadratic programs and refuses every perturbed probe on the
      second-order cone programs, where the relative-infeasibility
      score of the cached point exceeds the $10^{-2}$ limit; the
      warm-start therefore stays off there, and those warm curves
      nearly coincide with the cold solve (\Cref{sec:exp-warm}).
      Each of the 10 updates perturbed the leading $nT$ components of
      $q$, which store $-\mu_t$, by an independent relative
      perturbation of at most $10\%$.
      The reported time is the mean of the eight fastest.
\item \emph{Other solvers.}
      The reported time is the mean of 10 solves of the unchanged
      problem, each on a fresh factorization.
      Clarabel was restarted from its default point, with no
      warm-start.
      Mosek and Gurobi were started without the previous
      interior-point iterate, including the native quadratic path
      used for the Mosek QPs.
\end{itemize}
Tolerances are $10^{-8}$ on the gap and on feasibility for every
solver in the benchmark.
The static regularization of the Newton system \eqref{eq:cpr-kkt}
was $\varepsilon=10^{-8}$ on the timings other than the \gpu{} columns of \Cref{tab:portfolio}.
On the QPs the iteration keeps the $10^{-12}$ static
floor on the full KKT and a constant $10^{-6}$ shift on the dual
scaling, instead of letting the diagonal follow the duality measure;
both refinement layers are off.
The SOCPs keep the floor, budget two KKT corrections with
a $10^{-7}$ residual tolerance, enable them by
the automatic schedule once the duality measure drops below
$10^{-9}$, and set the cuDSS refinement to two steps at the same
threshold; the SOCP configuration sets that cuDSS schedule itself.
The baseline cold-solve measurements allowed $200$ iterations; the
tuned \gpu{} runs allowed
$100$ iterations with a $120$\,s time limit, the defaults of the
portfolio benchmarks.
The \gpu{} columns of \Cref{tab:portfolio} use the same
budget.

\paragraph{Settings selected on this family.}
The \gpu{} columns of \Cref{tab:portfolio} use the portfolio
benchmark settings.
On the QPs that is one Ruiz pass, both refinement layers off,
the $10^{-12}$ static floor on the full KKT,
$12$ threads, and $10$ nested-dissection levels.
On the SOCPs the KKT correction is budgeted at two steps with a
$10^{-7}$ residual tolerance and enabled at $10^{-9}$; the cuDSS
refinement stays off until the same threshold and then takes two
steps, with the SOCP configuration setting that schedule itself;
the thread count is $8$, and the
nested dissection uses $12$ levels.
Those programs factor the full KKT system.
The HSD loop runs on the host on the QP rows and on the device on
the SOCP rows of \Cref{tab:portfolio}; the rows of
\Cref{tab:n20000} select the host loop as well.
The Ruiz iteration and the automatic-refinement latch are those
of \Cref{sec:gpu-setup,sec:gpu-ir}.
In an earlier series, one perturbed solve in 30 on the $n{=}1000$,
$T{=}4$ SOCP did not reach the tolerance.
Clarabel uses its own refinement on these rows, so its iteration
counts are not comparable with \gpu{} even though the wall-clock
times are.

\paragraph{Accuracy certificate.}
KKT residuals of the published \gpu{} solves are reported in
\Cref{sec:exp-acc}.

\paragraph{Layer protocol.}
The layer tables use the canonical data of \Cref{tab:portfolio}.
\diffsolver{} uses the \gpu{} benchmark settings with the
warm-start off: one Ruiz pass on the
quadratic programs, and the SOCP configuration on the
second-order cone rows, with cuDSS refinement off until the duality
measure falls below $10^{-9}$ and two steps after that, together
with the cuDSS settings of that benchmark.
The adjoint factor adds two cuDSS refinement steps on the quadratic
programs and four on the second-order cone programs; more steps leave
the layer cosines unchanged.
The adjoint's two-block system carries a $10^{-8}$ diagonal
regularization on $I-\Dpi$ and is ordered with an eight-level
nested dissection, while the forward solve is unchanged: the
shallower tree keeps the leaf blocks dense enough for the
pivoting to avoid the regularized diagonal entries, which a
deeper tree isolates.
The layer is constructed once and each evaluation re-solves with a
perturbed cost through the pattern-preserving update of the solver,
which is the step a rebalancing or training loop takes: every entry of
the expected-return vector is multiplied by a fresh factor in
$(1\pm0.1)$, so the timed solves are non-first parameter updates.  The
forward solve and the backward pass are timed separately, the first
three pairs are discarded, and the entry is the mean of the eight
fastest of twenty evaluations in the run with the smallest median of three.
Reference layers were constructed once.
The CVXPYLayers baseline used Clarabel on the forward call and its
differentiation adjoint on the backward call.
The layer baseline of \Cref{tab:diff} is CVXPYLayers, whose
forward call uses Clarabel.
Moreau's GPU layer is the supplementary comparison in
\Cref{fig:exp-cvxlayer} and \Cref{sec:exp-cvxlayer}.
It received the same conic data and was timed over repeated
solve-and-adjoint evaluations at $10^{-8}$ tolerances, a
$200$-iteration budget, and warm-start off, with its remaining
settings at their defaults, including its automatic choice of
differentiation method.
Moreau-GPU was timed on the same instances and upstream gradient,
with gradients enabled and the same tolerances and iteration budget;
each entry is the mean of ten solve--adjoint pairs after one
discarded warm-up pair.
\Cref{tab:cvxlayer-perf} therefore times a layer step, a forward
solve plus a backward pass, rather than a warm $q$-update.
Only the layer tables include that backward pass.

\paragraph{Scope of the comparison.}
The benchmarked baselines are Clarabel, Mosek, Gurobi,
CuClarabel, QOCO-GPU, and Moreau (its CPU and GPU builds).
DiffQCP \cite{healey2025diffqcp} is not benchmarked as a layer
baseline: DiffQCP is a differentiation engine rather than a forward
solver, and as a CVXPYLayers backend its forward pass is the same
Clarabel solve that the CVXPYLayers baseline already times; its
backward contribution, the implicit KKT derivative, is the one
\diffsolver{} implements (\Cref{sec:diff}).
CBLIB, Netlib, entropy-dominated problems, and semidefinite
programs lie outside the protocol.

\section{Results}
\label{sec:evaluation}

\subsection{Forward Cold Solves}
\label{sec:exp-portfolio}

\Cref{tab:portfolio} reports the \gpu{} cold solve alongside the
baselines.
Clarabel, CuClarabel, and the one- and eight-thread Mosek and
Gurobi runs repeat the unchanged problem, as does Moreau-GPU, and
QOCO-GPU does so on the single-period rows where it is reported.
The \gpu{} cold-solve time is the mean of the eight fastest of 10
unchanged solves with the warm-start off, under the cold protocol
of \Cref{sec:experiments}.
Every QP and SOCP sequential cell reached the tolerance on
all ten solves.
The warm update of a perturbed $q$ is a different task and is
reported in \Cref{sec:exp-warm}.
The factor-model family and the cold-solve protocol follow the
companion paper \cite{zhao2026spocompanion}; the $n{=}20000$ rows,
the Moreau and QOCO baselines, and the decision-focused study are
new to this paper.
\begin{table*}[!t]
\centering
\scriptsize
\setlength{\tabcolsep}{1.8pt}
\caption{Solve time (ms), iterations in parentheses. All tabulated times are
cold-solve times of the unchanged problem: default start, warm-start off, the \gpu{}
warm-start off, and CVXPY's previous iterate unused
(\Cref{sec:experiments}). Clarabel, CuClarabel, Mosek, and Gurobi report the
mean of 10 such solves. The \gpu{} columns were measured with the
reference build. QP settings follow the portfolio QP benchmark: 12
threads, 10 nested-dissection levels, one Ruiz pass, and iterative
refinement off. The QP rows keep the full KKT with the
$10^{-12}$ static floor; that path holds the iteration count at 10 to 14
on every QP row.
SOCP settings follow the portfolio SOCP benchmark: 8
threads and 12 nested-dissection levels. cuDSS
iterative refinement stays off until the duality measure drops below
$10^{-9}$, and is then two steps. Warm start is off on both.
Each \gpu{} row runs in its own process. Its sequential time is the mean
of the eight fastest of 10 solves on a reused symbolic factorization, and
its iteration count is the mean of the same eight solves, rounded; an
untimed solve precedes the 10 timed QP solves, and one construction and
solve is discarded before the 10 timed SOCP solves. The cell is the run
with the smallest median solve among three independent such runs, because
cuDSS's execution mode can occasionally make the numeric factorization
about nine times as expensive at an unchanged iteration count. The \gpu{} first column instead
times the setup and solve calls together, so that every call
includes the symbolic analysis; each of its ten calls runs in a fresh
process and builds a fresh object, and the cell is the mean of the five
fastest. Its iteration count is the mean of those five solves, rounded. A
sequential cell is blank when fewer than eight of the ten solves reached
the $10^{-8}$ tolerance, and a first cell is blank when none of the ten calls
did. A dagger on a first cell would mark a mean taken over the calls that
reached the tolerance; no cell carries one here, because every call did.
The first column is excluded from the bold comparison. Blank sequential cells are omitted from it as well. QOCO-GPU is called through CVXPY's QOCO interface with the CUDA
backend and is reported on the single-period QP rows only, where every timed
solve reached the $10^{-8}$ tolerance; its time is the mean of the eight
fastest of 10 solves. The remaining QOCO-GPU cells are not reported: the multi-period
QP solves did not reach the $10^{-8}$ tolerance (most stopped at its
$10^{-5}$ inaccurate threshold), and on the second-order cone rows its CUDA
backend ran nearly two orders of magnitude slower than its own CPU path in
this build, so neither is a like-for-like comparison
(\Cref{sec:exp-portfolio}). Moreau-GPU (moreau 0.5.0 with its CUDA backend,
cuDSS~1.0.0) is called on the same canonical data with default $10^{-8}$
tolerances and is reported on every row; cuDSS iterative refinement is
disabled on the QPs, and one step is used on the SOCPs except the
$n{=}1000$, $T{=}3$ row, which needs two; this is the fastest setting
tested that reaches the tolerance on all 10 solves of every row. Its
time is the
mean of the eight fastest of 10 solves, and construction is outside the
timer. Bold marks the
shortest cold solve in the row among Clarabel,
CuClarabel, Mosek, Gurobi, QOCO-GPU, Moreau-GPU, and \gpu{} sequential.}
\label{tab:portfolio}
\begin{tabular}{@{}l cccccccc cc@{}}
\toprule
& \multicolumn{10}{c}{unchanged problem, no warm-start} \\
\cmidrule(lr){2-11}
Instance & Clarabel & CuClarabel & \makecell{Mosek\\{\scriptsize 1-thr}} & \makecell{Mosek\\{\scriptsize 8-thr}} & \makecell{Gurobi\\{\scriptsize 1-thr}} & \makecell{Gurobi\\{\scriptsize 8-thr}} & QOCO-GPU & Moreau-GPU & \makecell{\gpu{}\\{\scriptsize first}} & \makecell{\gpu{}\\{\scriptsize sequential}} \\
\midrule
QP $n{=}200$, $k{=}50$ & \textbf{3.02} (10) & 68.1 (10) & 3.94 (10) & 4.35 (10) & 4.37 (14) & 4.63 (14) & 107 (11) & 17 (9) & 16.0 (10) & 7.3 (10) \\
QP $n{=}500$, $k{=}50$ & \textbf{6.91} (11) & 78.7 (11) & 9.12 (12) & 9.45 (12) & 9.48 (16) & 10.6 (16) & 117 (12) & 18 (10) & 20.8 (11) & 9.4 (11) \\
QP $n{=}500$, $k{=}50$, $T{=}2$ & 26.4 (12) & 86.0 (12) & 38.8 (12) & 39.0 (12) & 39.0 (16) & 33.3 (18) & --- & 26 (11) & 31.9 (11) & \textbf{13.4} (11) \\
QP $n{=}500$, $k{=}50$, $T{=}3$ & 54.5 (13) & 104.1 (13) & 154 (12) & 158 (12) & 101 (17) & 63.1 (18) & --- & 33 (11) & 47.3 (12) & \textbf{21.2} (12) \\
QP $n{=}500$, $k{=}50$, $T{=}4$ & 90.5 (13) & 117.5 (13) & 232 (12) & 234 (12) & 168 (17) & 87.0 (19) & --- & 42 (12) & 64.2 (12) & \textbf{27.0} (12) \\
QP $n{=}1000$, $k{=}50$ & 15.6 (12) & 80.8 (12) & 17.7 (12) & 17.7 (12) & 17.1 (15) & 18.7 (17) & 133 (13) & 23 (11) & 25.3 (11) & \textbf{10.3} (11) \\
QP $n{=}1000$, $k{=}50$, $T{=}2$ & 54.2 (13) & 98.5 (13) & 67.1 (13) & 66.2 (13) & 75.2 (16) & 56.2 (18) & --- & 33 (11) & 46.3 (12) & \textbf{18.0} (12) \\
QP $n{=}1000$, $k{=}50$, $T{=}3$ & 102 (13) & 111.4 (13) & 111 (12) & 112 (12) & 179 (16) & 101 (18) & --- & 42 (11) & 67.3 (12) & \textbf{24.8} (12) \\
QP $n{=}1000$, $k{=}50$, $T{=}4$ & 169 (13) & 120.7 (13) & 182 (13) & 179 (13) & 320 (16) & 180 (19) & --- & 55 (12) & 95.4 (12) & \textbf{32.3} (12) \\
QP $n{=}2000$, $k{=}50$ & 34.8 (13) & 92.9 (13) & 48.7 (14) & 50.0 (14) & 33.9 (17) & 40.8 (19) & 147 (14) & 32 (12) & 28.9 (12) & \textbf{13.6} (12) \\
QP $n{=}5000$, $k{=}50$ & 95.5 (14) & 118.6 (14) & 128 (15) & 129 (15) & 90.9 (19) & 104 (21) & 229 (15) & 57 (13) & 77.7 (12) & \textbf{24.1} (12) \\
QP $n{=}5000$, $k{=}50$, $T{=}2$ & 328 (15) & 171.8 (15) & 382 (14) & 356 (14) & 458 (20) & 353 (22) & --- & 139 (16) & 182.9 (14) & \textbf{55.7} (14) \\
QP $n{=}5000$, $k{=}50$, $T{=}3$ & 630 (15) & 239.5 (15) & 658 (14) & 573 (14) & 1091 (21) & 654 (22) & --- & 186 (16) & 295.1 (14) & \textbf{87.0} (14) \\
QP $n{=}5000$, $k{=}50$, $T{=}4$ & 1311 (16) & 291.5 (16) & 1019 (14) & 868 (14) & 1834 (19) & 1412 (22) & --- & 243 (16) & 429.4 (14) & \textbf{121.1} (14) \\
QP $n{=}10000$, $k{=}100$ & 1647 (15) & 199.0 (15) & 414 (13) & 390 (13) & 428 (19) & 263 (22) & 246 (16) & 148 (15) & 251.1 (13) & \textbf{63.1} (13) \\
\midrule
SOCP $n{=}200$, $k{=}50$ & \textbf{8.40} (16) & 135.9 (16) & 8.84 (10) & 8.76 (10) & 31.5 (15) & 35.2 (16) & --- & 40 (16) & 28.4 (13) & 14.5 (12) \\
SOCP $n{=}500$, $k{=}50$ & 19.1 (17) & 148.1 (17) & \textbf{13.4} (15) & 14.1 (15) & 109 (18) & 74.6 (19) & --- & 52 (17) & 38.1 (12) & 16.2 (12) \\
SOCP $n{=}500$, $k{=}50$, $T{=}2$ & 70.5 (21) & 200.1 (21) & 48.0 (16) & 48.3 (16) & 186 (19) & 140 (20) & --- & 83 (21) & 59.0 (13) & \textbf{27.0} (13) \\
SOCP $n{=}500$, $k{=}50$, $T{=}3$ & 128 (21) & 214.3 (21) & 168 (15) & 169 (15) & 355 (20) & 228 (23) & --- & 108 (21) & 77.5 (13) & \textbf{34.9} (13) \\
SOCP $n{=}500$, $k{=}50$, $T{=}4$ & 210 (21) & 250.9 (22) & 251 (14) & 251 (14) & 614 (20) & 364 (24) & --- & 137 (22) & 101.0 (13) & \textbf{45.7} (13) \\
SOCP $n{=}1000$, $k{=}50$ & 46.9 (21) & 191.7 (21) & 28.6 (17) & 29.1 (17) & 120 (18) & 117 (23) & --- & 87 (21) & 50.1 (13) & \textbf{22.2} (13) \\
SOCP $n{=}1000$, $k{=}50$, $T{=}2$ & 147 (23) & 230.7 (23) & 78.9 (15) & 77.3 (15) & 380 (21) & 271 (23) & --- & 138 (23) & 81.3 (14) & \textbf{34.4} (14) \\
SOCP $n{=}1000$, $k{=}50$, $T{=}3$ & 262 (23) & 252.1 (23) & 133 (14) & 134 (14) & 734 (20) & 428 (20) & --- & 203 (23) & 117.8 (15) & \textbf{50.8} (15) \\
SOCP $n{=}1000$, $k{=}50$, $T{=}4$ & 419 (23) & 286.1 (23) & 225 (16) & 207 (16) & 1214 (22) & 662 (21) & --- & 206 (23) & 157.9 (16) & \textbf{67.5} (16) \\
SOCP $n{=}2000$, $k{=}50$ & 96.2 (21) & 205.1 (21) & 57.4 (18) & 59.2 (18) & 241 (17) & 252 (26) & --- & 133 (21) & 64.4 (15) & \textbf{27.0} (15) \\
SOCP $n{=}5000$, $k{=}50$ & 246 (21) & 250.1 (21) & 158 (20) & 160 (20) & 758 (21) & 661 (23) & --- & 296 (21) & 111.9 (14) & \textbf{35.1} (14) \\
SOCP $n{=}5000$, $k{=}50$, $T{=}2$ & 871 (26) & 430.5 (27) & 507 (18) & 466 (18) & 2455 (24) & 1998 (25) & --- & 603 (27) & 253.4 (18) & \textbf{79.5} (18) \\
SOCP $n{=}5000$, $k{=}50$, $T{=}3$ & 1851 (28) & 520.4 (27) & 815 (17) & 719 (17) & 5180 (26) & 3718 (29) & --- & 781 (27) & 420.7 (18) & \textbf{133.1} (18) \\
SOCP $n{=}5000$, $k{=}50$, $T{=}4$ & 3233 (27) & 656.6 (29) & 1337 (17) & 1332 (19) & 8064 (24) & 6675 (32) & --- & 1023 (29) & 627.3 (22) & \textbf{230.0} (22) \\
SOCP $n{=}10000$, $k{=}100$ & 1036 (24) & 441.3 (24) & 517 (16) & 477 (16) & 3464 (20) & 2438 (26) & --- & 802 (24) & 319.8 (17) & \textbf{85.6} (17) \\
\bottomrule
\end{tabular}
\end{table*}

\paragraph{Quadratic programs.}
On the unchanged problem, the \gpu{} cold solve takes
$24.1$\,ms on the $n{=}5000$ quadratic program, against
$95.5$\,ms for Clarabel, $128$\,ms for single-thread Mosek, and
$90.9$\,ms for single-thread Gurobi.
The \gpu{} time grows from $7.3$\,ms in $10$ iterations at
$n{=}200$ to $13.6$\,ms in $12$ at $n{=}2000$, and is
$24.1$\,ms in $12$ iterations at $n{=}5000$.
The time per iteration grows from $0.7$\,ms at $n{=}200$ to
$2.0$\,ms at $n{=}5000$.
Clarabel is faster on the single-period rows at $n{=}200$ and
$n{=}500$; \gpu{} is faster on the single-period rows from
$n{=}1000$ through $n{=}10000$ and on every multi-period row.
Moreau-GPU is the closest of the other GPU solvers and is still
more than twice as slow at $n{=}10000$ ($148$ against $63.1$\,ms).
QOCO-GPU is slower than that solve on every single-period row
where it is reported
(\Cref{tab:portfolio}).

\paragraph{Second-order cone programs.}
On the SOCPs, Clarabel is faster at $n{=}200$, and single-thread
Mosek is faster at $n{=}200$ and $n{=}500$ (\Cref{tab:portfolio});
\gpu{} is faster than Clarabel from $n{=}500$ and than Mosek from
$n{=}1000$, where it takes $22.2$\,ms against $28.6$\,ms, and it
stays ahead through $n{=}10000$ ($85.6$\,ms, against $0.52$--$3.46$\,s
for single-thread Mosek, Clarabel, and Gurobi, with Gurobi's
barrier the slowest).
The $n{=}5000$, $T{=}4$ row reaches the tolerance in $22$ iterations,
$230.0$\,ms.

\begin{figure*}[!t]
\centering
\includegraphics[width=\textwidth]{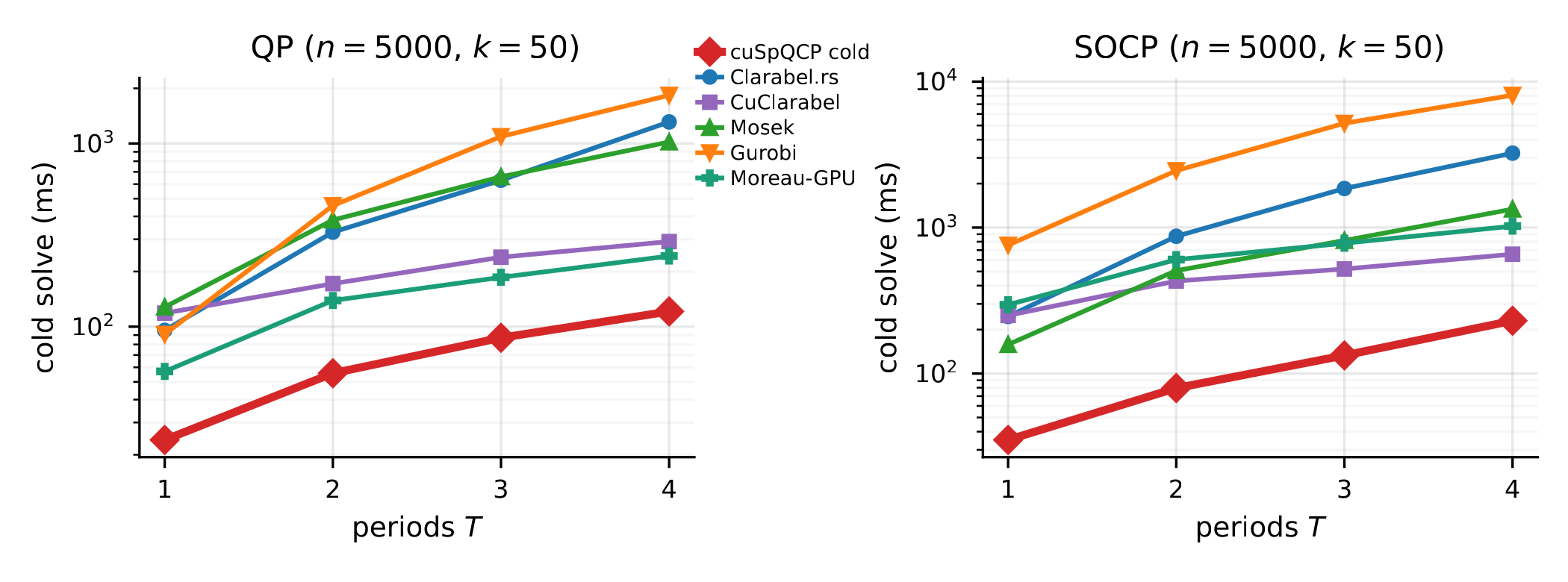}
\caption{Multi-period scaling at $n=5000$, $k=50$, on cold solves
only, which is the task every solver in the figure shares. The
\gpu{} curve is the cold solve of
\Cref{tab:portfolio}; the warm update of \gpu{} at the same
sizes is reported in \Cref{sec:exp-warm} and is not plotted here,
because no other solver in the figure has a warm update.
The Mosek
and Gurobi curves are their single-thread configurations.
QOCO-GPU is not reported on these rows
(\Cref{sec:exp-portfolio}). The Moreau-GPU curve is its column of
\Cref{tab:portfolio}.}
\label{fig:perf-mp}
\end{figure*}

\paragraph{Scaling across periods.}
Holding $n$ fixed and increasing $T$ multiplies the variable count
and the row count by $T$, and with them the order
of the KKT matrix.
\Cref{fig:perf-mp} plots the cold solves at $n{=}5000$.
On the QP rows at every $T$, the cold solve of
\gpu{} stays ahead of single-thread Clarabel, Mosek, and Gurobi,
and at $T{=}2$ ($55.7$\,ms against Clarabel's $328$\,ms) it is
also ahead of Moreau-GPU at $139$\,ms.
The \gpu{} times reuse a symbolic factorization that lies outside
the timer; Clarabel, Mosek, and Gurobi rebuild a factorization on
every solve (\Cref{sec:experiments}).
On the QP, \gpu{} takes $24.1$\,ms in $12$ iterations at $T{=}1$,
$55.7$\,ms in $14$ at $T{=}2$, $87.0$\,ms in $14$ at $T{=}3$,
and $121.1$\,ms in $14$ iterations at $T{=}4$.
From $T{=}1$ to $T{=}4$ the wall-clock factor is $5.0$.
The time per iteration grows from $2.0$\,ms to $8.6$\,ms, a
factor of $4.3$, and the iteration count grows by a factor of
$1.2$.
Clarabel's wall time from $T{=}1$ to $T{=}4$ grows by a factor of
$13.7$, with the iteration count moving from $14$ to $16$;
single-thread Mosek and Gurobi grow by factors of $8.0$ and $20$,
with iteration counts from $15$ to $14$ and from $19$ to $19$.
The growth in time per iteration is a factor of $12$ for Clarabel,
$8.5$ for Mosek, and $20$ for Gurobi.
The variables, the nonnegative rows, and the equalities all scale
with $T$, so the KKT order grows proportionally to $T$ and the
time per iteration grows with it.
Each iteration factors one KKT matrix, and the order of that
matrix grows in proportion to $T$.
On this remeasurement the QP iteration count grows only from
$12$ to $14$, so the wall-clock factor follows the growth of the
work per iteration.
On the SOCP the iteration count stays at $18$ from $T{=}2$ through
$T{=}3$ and reaches $22$ at $T{=}4$.
\gpu{} takes $35.1/79.5/133.1/230.0$\,ms in $14,18,18,22$
iterations.
From $T{=}1$ to $T{=}4$ the wall-clock factor is $6.6$.
The time per iteration grows from $2.5$\,ms to $10.5$\,ms, a
factor of $4.2$, and the iteration count grows by a factor of
$1.6$.
Clarabel, single-thread Mosek, and single-thread Gurobi grow in
wall time from $T{=}1$ to $T{=}4$ by factors of $13.1$, $8.5$,
and $10.6$.

\paragraph{GPU solvers and thread counts.}
\gpu{} and CuClarabel link against cuDSS~0.8.0, QOCO-GPU against
the cuDSS~0.7.1 runtime its wheel requires, and Moreau-GPU against
cuDSS~1.0.0.
The performance difference among these releases is limited.
Setting that difference aside, the cold solves in
\Cref{tab:portfolio} order the GPU solvers as follows.
On every QP and SOCP row the \gpu{} sequential cold solve is the
fastest of the GPU solvers.
On the QPs the remaining order is stable in $n$ and in $T$:
Moreau-GPU, then CuClarabel; QOCO-GPU is reported only on the
single-period rows, where every timed solve reached $10^{-8}$, and
is the slowest of the four where it is reported.
At $n{=}5000$ the QP times are $24.1$\,ms for \gpu{}, $57$\,ms for
Moreau-GPU, $118.6$\,ms for CuClarabel, and $229$\,ms for QOCO-GPU.
On the SOCPs, Moreau-GPU is faster than CuClarabel on every row
through $n{=}2000$, and CuClarabel is faster on every row from
$n{=}5000$ to $n{=}10000$.
At $n{=}5000$ the SOCP times are $35.1$\,ms for \gpu{}, $250.1$\,ms
for CuClarabel, and $296$\,ms for Moreau-GPU; QOCO-GPU is not
reported on the cone rows.
The iteration counts are lower for \gpu{} on both: $12$ against
$14$ on that QP and $14$ against $21$ on the SOCP.
The gap between \gpu{} and CuClarabel, $24.1$\,ms against
$118.6$\,ms on the $n{=}5000$ QP and $35.1$\,ms against
$250.1$\,ms on the SOCP, is larger than that iteration difference.
The canonical forms are the same (\Cref{sec:experiments}).
The setup path is not isolated by the ablations.
Together with the $12\%$ cost of disabling the two-right-hand-side
batch on the $n{=}5000$ SOCP (\Cref{sec:exp-ablate}), the measured
mechanisms leave most of the gap against CuClarabel unaccounted
for.
The CPU comparisons quote the single-thread Mosek and Gurobi times.
On those solvers eight threads slow the smaller problems and
shorten the larger ones, and the saving grows as the KKT order
grows.
On the single-period QPs, eight threads are slower than or equal to
one thread through $n{=}5000$ and faster only at $n{=}10000$, where
Mosek falls from $414$\,ms to $390$\,ms and Gurobi from $428$\,ms to
$263$\,ms.
Increasing $T$ brings the same gain to a smaller $n$: at
$n{=}5000$, $T{=}4$, eight threads reduce Mosek from $1019$\,ms to
$868$\,ms and Gurobi from $1834$\,ms to $1412$\,ms.
The SOCP rows follow this less uniformly.
Gurobi's barrier is already expensive at moderate $n$, so eight
threads help on some of those rows well before $n{=}10000$: at
$n{=}500$ they cut the SOCP from $109$\,ms to $74.6$\,ms, whereas
at the same size they still slow the single-period QP.
That shift concerns only the one-thread against eight-thread
comparison.
On every row of \Cref{tab:portfolio} where
a CPU solver is the fastest, that solver is the same at one
thread and at eight. Where \gpu{} leads, it leads at both thread
counts of Mosek and Gurobi.

\subsection{Cold Solves and Scaling to 20{,}000 Assets}
\label{sec:exp-first}
\label{sec:exp-n20000}

\begin{figure*}[!t]
\centering
\includegraphics[width=\textwidth]{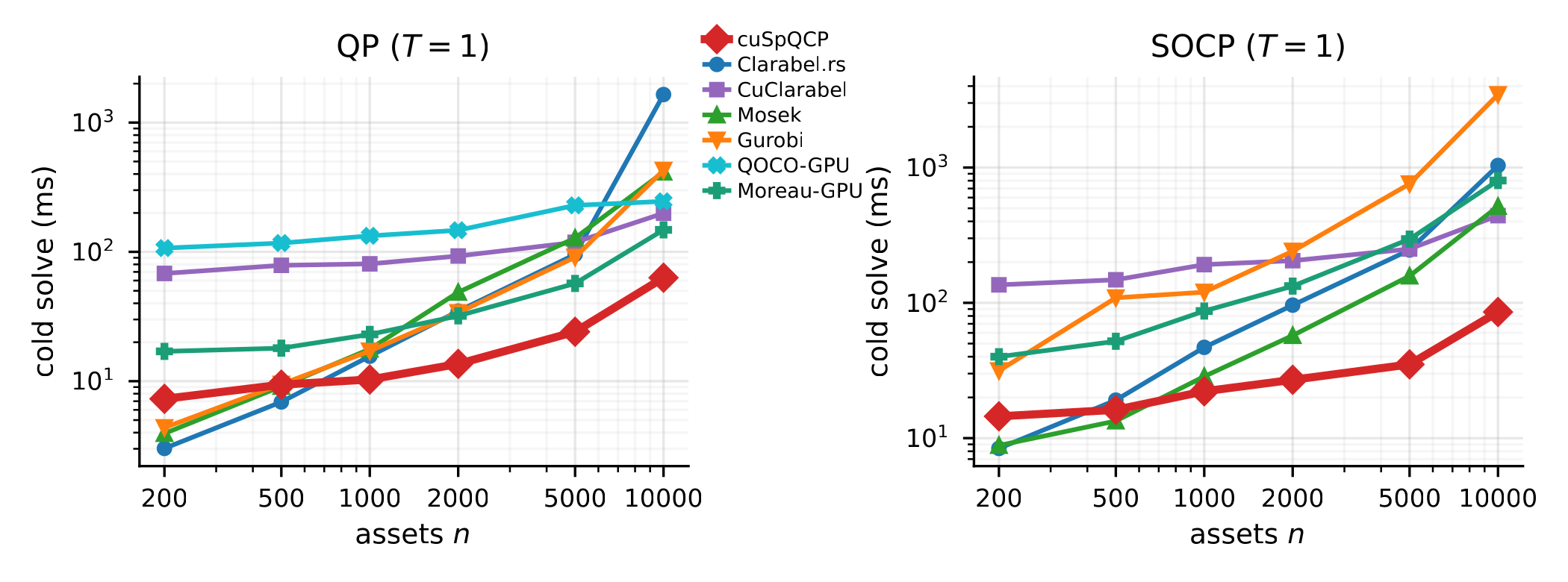}
\caption{Cold-solve time versus problem size at $T=1$, from the
cold-solve columns of \Cref{tab:portfolio}
(\Cref{sec:experiments}); the \gpu{} curve is its sequential column.
The factor count is $k{=}50$ except at $n{=}10000$, where
$k{=}100$; the last point therefore scales both dimensions.
The Mosek and Gurobi
curves are their single-thread configurations. The QOCO-GPU curve
is the single-period QP time in \Cref{tab:portfolio}; it is not
shown on the SOCP panel, where it is not reported. The Moreau-GPU
curve is its column of \Cref{tab:portfolio}.}
\label{fig:perf-first}
\end{figure*}

\Cref{fig:perf-first} plots the $T{=}1$ QP and SOCP cold-solve
times of \Cref{tab:portfolio}; every curve is drawn from that
table's series, so the figure and the table report the same
experiment and the ranking is that of the table.
The factor count is $k{=}50$ on the rows through $n{=}5000$ and
$k{=}100$ at $n{=}10000$, so the last point scales both the asset
and the factor dimensions.

\Cref{tab:n20000} reports cold solves at
$n{=}20000$ ($k{=}200$, $T{=}1$), a separate measurement rather
than a continuation of the $10{,}000$-asset row: \gpu{} takes
$225$\,ms on the QP and $481$\,ms on the SOCP, against
$20.4$\,s and $23.7$\,s for Clarabel and $1.88$\,s and
$2.37$\,s for Mosek.
The \gpu{} result is a re-solve of a factorization already built;
the setup ($222$\,ms on the QP, $186$\,ms on the SOCP) lies
outside the timer, while the baselines rebuild the factorization
on every solve. A first call, setup and solve together, takes
$648$\,ms on the QP and $825$\,ms on the SOCP.
Moreau-GPU is not reported at this size, because it ran out of
memory.
\begin{table}[!t]
\centering
\caption{Cold solves at $n{=}20000$, $k{=}200$, $T{=}1$, on the same generator and seed as \Cref{tab:portfolio}.
Every tabulated time is a cold solve. \gpu{} reports the mean of the eight fastest solves that reached the $10^{-8}$ tolerance on the rebuilt binary, and its cell is the run with the smallest median solve among three independent runs; Clarabel, Mosek, and Gurobi report the mean of 10 solves, in which every solve builds a fresh factorization; the \gpu{} solves reuse the symbolic factorization; a first-solve comparison is reported in \Cref{sec:exp-n20000}. Moreau-GPU is omitted because it ran out of memory (OOM) at this size. Bold marks the shortest cold solve in the row. Native solver-call time only, iterations in parentheses. CuClarabel and the eight-thread Mosek and Gurobi configurations were not run at this size.}
\label{tab:n20000}
\scriptsize
\setlength{\tabcolsep}{3pt}
\begin{tabular}{@{}lcccc@{}}
\toprule
Family & Clarabel & \gpu{} & Mosek & Gurobi \\
\midrule
QP   & $20445$ (16) & $\mathbf{224.6}$ (14) & $1883$ (12) & $2697$ (20) \\
SOCP & $23740$ (26) & $\mathbf{480.8}$ (24) & $2367$ (16) & $20612$ (22) \\
\bottomrule
\end{tabular}
\end{table}

\subsection{Accuracy}
\label{sec:exp-acc}

A time is comparable only if the solve reached the protocol
tolerance, so this subsection reports the accuracy supporting each
reported time.
\Cref{tab:portfolio-obj} compares the mean objective of
Clarabel, \gpu{}, and Mosek on the QP and SOCP families at
$T{=}1$, with $k{=}50$ on the rows through $n{=}5000$ and
$k{=}100$ at $n{=}10000$; across the eight rows the \gpu{} and
Clarabel objectives stay within $1.7\times10^{-7}$ relative of
each other, and within $5.4\times10^{-8}$ on all but one.
Mosek's objective drifts from the \gpu{} and Clarabel objectives
as the size grows, reaching
$1.0\times10^{-6}$ on the QPs (largest at $n{=}5000$) and
$8.2\times10^{-5}$ on the SOCPs (at $n{=}10000$), although each
solver terminates as optimal on its own stopping test at the same
$10^{-8}$ setting.
On the $T{=}1$ QP at $n{=}5000$, the KKT residual of the \gpu{}
solution matches Clarabel's to the reported digits:
$1.2\times10^{-10}$ in primal feasibility,
$8.6\times10^{-12}$ in dual feasibility, and $5.5\times10^{-9}$
in the gap (\Cref{tab:residuals}); the SOCP rows meet the same
stopping test.
\begin{table}[t]
\centering
\caption{Clarabel-form residuals of \eqref{eq:kkt} on the
$T{=}1$ factor-model QP of the benchmark family (seed~42, $k{=}50$),
$\mathrm{pres}=\|Ax+s-b\|_2/(1+\|b\|_2)$,
$\mathrm{dres}=\|Px+q+A^\top z\|_2/(1+\|q\|_2)$,
$\mathrm{gap}=|s^\top z|/(1+|f|)$.
Clarabel and \gpu{} meet the $10^{-8}$ protocol
by one to five orders of magnitude.
Mosek on the same $(P,q,A,b)$ reports its own
relative gap and solution status;
we do not reconstruct Clarabel-form $(s,z)$ from Mosek duals.
\Cref{tab:portfolio-obj} compares objectives only.}
\label{tab:residuals}
\small
\setlength{\tabcolsep}{3pt}
\begin{tabular}{@{}llccc@{}}
\toprule
$n$ & Solver & pres & dres & gap \\
\midrule
$5000$ & Clarabel
  & $1.2{\times}10^{-10}$ & $8.6{\times}10^{-12}$ & $5.5{\times}10^{-9}$ \\
$5000$ & \gpu{}
  & $1.2{\times}10^{-10}$ & $8.6{\times}10^{-12}$ & $5.5{\times}10^{-9}$ \\
$20000$ & Clarabel
  & $5.3{\times}10^{-11}$ & $9.7{\times}10^{-12}$ & $7.2{\times}10^{-9}$ \\
$20000$ & \gpu{}
  & $5.2{\times}10^{-11}$ & $9.7{\times}10^{-12}$ & $7.2{\times}10^{-9}$ \\
$5000$ & Mosek (native)
  & $1.3{\times}10^{-9\,\ast}$ & --- & $7.5{\times}10^{-10}$ \\
$20000$ & Mosek (native)
  & $3.0{\times}10^{-9\,\ast}$ & --- & $2.0{\times}10^{-8}$ \\
\bottomrule
\end{tabular}
\\[0.4em]
{\footnotesize $^\ast$Mosek native constraint violation (infinity
norm), not Clarabel $\mathrm{pres}$.
Both Mosek runs report the optimal solution status.}
\end{table}

Floating-point addition is not associative, so the GPU's parallel
reductions make identical instances not bitwise reproducible; the
run-to-run spread of the objective (at most
$9.5\times10^{-12}$ relative) is far below the gaps discussed
here.

\begin{table*}[!t]
\centering
\small
\setlength{\tabcolsep}{3.5pt}
\caption{Mean objective values on the QP and SOCP families at $T{=}1$ ($k{=}50$ for $n\le5000$; $k{=}100$ at $n{=}10000$).
Each tabulated objective is the mean over 10 consecutive re-solves of the same instance with unchanged data, after one discarded warmup solve.
All three solvers stop at a tolerance of $10^{-8}$ on both the duality gap and the feasibility residuals (\Cref{sec:experiments}).
The last two columns report $(f_{\mathrm{S}}-f_{\mathrm{C}})/|f_{\mathrm{C}}|$ and $(f_{\mathrm{S}}-f_{\mathrm{M}})/|f_{\mathrm{M}}|$, where $f_{\mathrm{C}}$, $f_{\mathrm{S}}$, and $f_{\mathrm{M}}$ are the Clarabel, \gpu{}, and Mosek objectives of the row; a positive value means that the \gpu{} objective is the larger and therefore, for this minimization, less optimal.
Clarabel and \gpu{} agree to within $1.7\times10^{-7}$ relative, and to within $5.4\times10^{-8}$ on all but one row, while Mosek's offset reaches $1.0\times10^{-6}$ on the QPs (largest at $n{=}5000$) and $8.2\times10^{-5}$ on the SOCPs (at $n{=}10000$).}
\label{tab:portfolio-obj}
\begin{tabular}{@{}l rrrrr@{}}
\toprule
Instance & Clarabel & \gpu{} & Mosek & \makecell{\gpu{} vs.\\Clarabel} & \makecell{\gpu{} vs.\\Mosek} \\
\midrule
QP $n{=}200$     & $-0.0651169584$ & $-0.0651169600$ & $-0.0651169583$ & $-2.5\times10^{-8}$ & $-2.6\times10^{-8}$ \\
QP $n{=}1000$    & $-0.0989132616$ & $-0.0989132604$ & $-0.0989132026$ & $+1.2\times10^{-8}$ & $-5.8\times10^{-7}$ \\
QP $n{=}5000$    & $-0.1108230400$ & $-0.1108230376$ & $-0.1108229218$ & $+2.2\times10^{-8}$ & $-1.0\times10^{-6}$ \\
QP $n{=}10000$   & $-0.1115028981$ & $-0.1115028921$ & $-0.1115028494$ & $+5.4\times10^{-8}$ & $-3.8\times10^{-7}$ \\
\midrule
SOCP $n{=}200$   & $0.0400222945$ & $0.0400222877$ & $0.0400223041$ & $-1.7\times10^{-7}$ & $-4.1\times10^{-7}$ \\
SOCP $n{=}1000$  & $-0.0418877005$ & $-0.0418877005$ & $-0.0418871762$ & $<1.0\times10^{-10}$ & $-1.3\times10^{-5}$ \\
SOCP $n{=}5000$  & $-0.0763768503$ & $-0.0763768494$ & $-0.0763758980$ & $+1.2\times10^{-8}$ & $-1.2\times10^{-5}$ \\
SOCP $n{=}10000$ & $-0.0818242144$ & $-0.0818242129$ & $-0.0818174921$ & $+1.8\times10^{-8}$ & $-8.2\times10^{-5}$ \\
\midrule
\bottomrule
\end{tabular}
\end{table*}

\subsection{Mechanism Ablations}
\label{sec:exp-ablate}

The preceding subsections measure the solver as a whole. This
one tests whether the external refinement schedule changes the
factorization or the wall-clock time, holding everything else
fixed on the current canonical form.
\Cref{tab:ablate} pairs the automatic schedule against refinement
on every iteration on the same instances.

The batched two-right-hand-side solve and the warm-start leave the
factorization untouched.
The warm-start changes the starting point, so its effect is reported
in \Cref{sec:exp-warm}, with the caveat recorded there: on the
second-order cones the screen refuses the candidate, so that
comparison is a comparison of default starts.
Disabling the two-right-hand-side batch of \Cref{sec:gpu-cudss}
costs $12\%$ on the $n{=}5000$ SOCP in the same
session,\footnote{The batch-switch timing is from the same session
as \Cref{tab:portfolio} and is not tabulated.} with no consistent
effect on the QPs; the saving grows with the problem. The remaining
tunables (nested-dissection depth, centering exponent, Ruiz pass
budget) were selected by small sweeps, and the chosen settings
match or beat the alternatives on the rows probed.

\begin{table}[!t]
\centering
\caption{Refinement ablation on the current canonical form, the mean
of the fastest eight of ten warm updates of $q$ per setting, SM clock
$1890$\,MHz. The iteration count is the same in every column.
\emph{none} requests no KKT refinement, \emph{every} applies a
two-step KKT correction on every iteration, and \emph{auto} is the
automatic KKT schedule; the SOCP configuration sets the library
refinement schedule itself, so the three measured arms share it and their
measured times agree within the run-to-run spread. Times in ms;
\emph{effect} is the relative change from \emph{none} to \emph{auto}.}
\label{tab:ablate}
\small
\setlength{\tabcolsep}{4pt}
\begin{tabular}{@{}llrrrr@{}}
\toprule
Mechanism & Instance & none & every & auto & effect \\
\midrule
Refinement & $n{=}500$   & $16.8$ & $16.3$ & $16.2$ & $-3.6\%$ \\
Refinement & $n{=}5000$  & $34.7$ & $34.9$ & $34.5$ & $-0.6\%$ \\
Refinement & $n{=}10000$ & $84.7$ & $85.2$ & $85.2$ & $+0.7\%$ \\
\bottomrule
\end{tabular}
\end{table}

The three settings coincide to within the run-to-run spread of the
timings on every row.
The SOCP configuration sets the library refinement schedule itself,
so the three measured arms share it; the KKT budget differs, but the measured
iteration count and wall-clock time do not, and the table does not
resolve a refinement-count difference.
The schedule is therefore not the source of any measured speedup
in this paper; it is retained because it decides the accuracy of
the last iterations, which is where the $10^{-8}$ tolerance is met.
On the quadratic programs both layers are off, as recorded with the
protocol, and the factor diagonal keeps the $10^{-12}$ static floor.

\subsection{Warm-Start in Rebalancing Loops}
\label{sec:exp-warm}

\begin{figure*}[!t]
\centering
\includegraphics[width=0.97\textwidth]{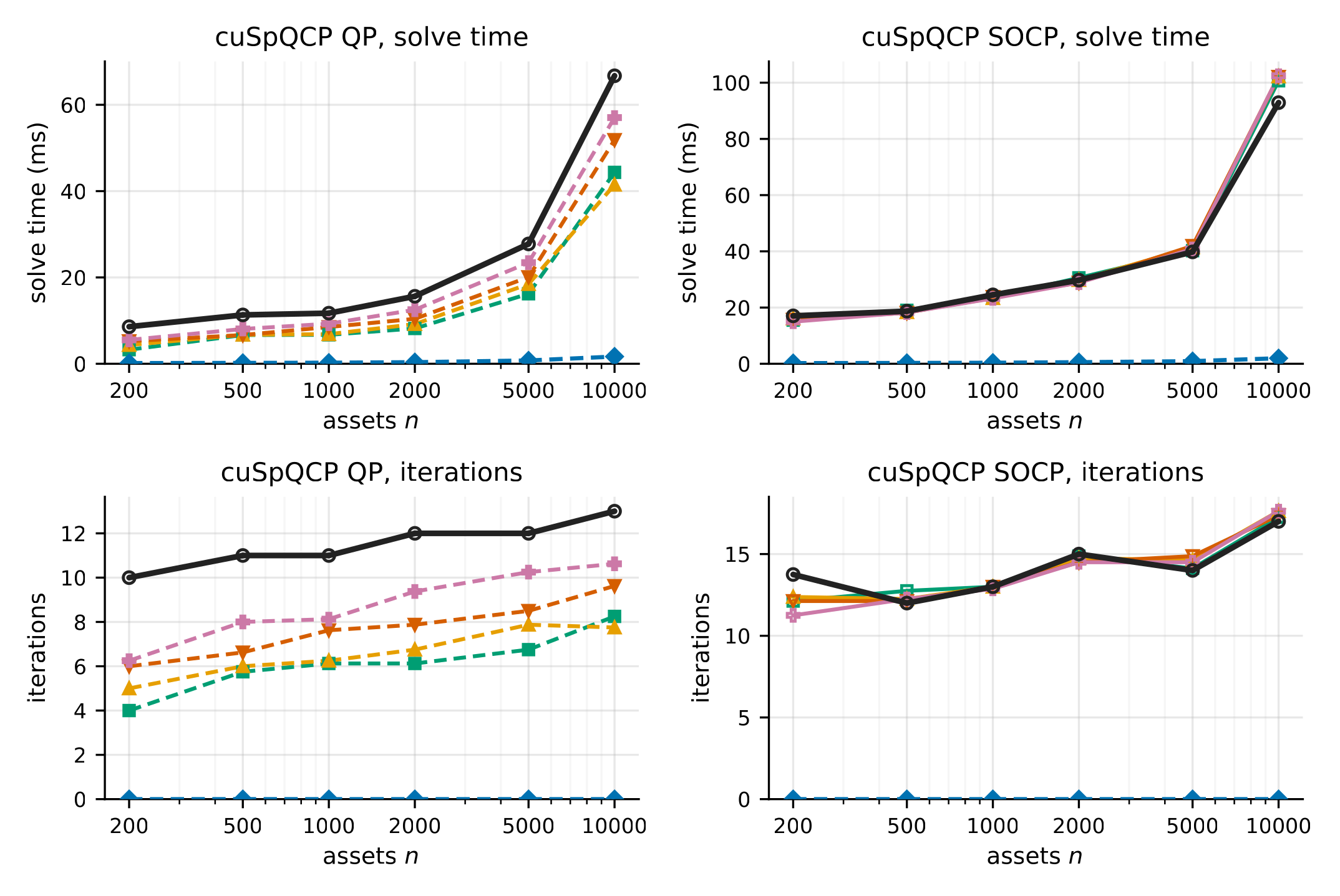}\\[0pt]
\makebox[0.97\textwidth][l]{%
\begin{minipage}[c]{0.485\textwidth}
\includegraphics[width=\linewidth]{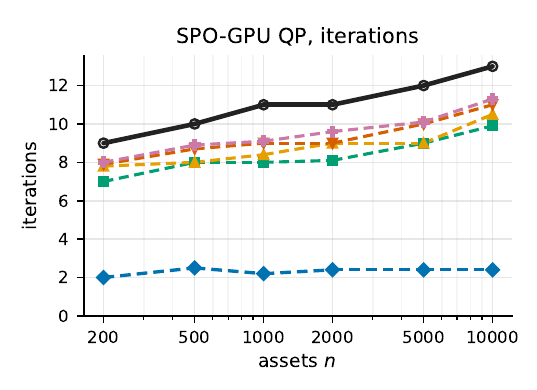}
\end{minipage}\hfill
\begin{minipage}[c]{0.485\textwidth}
\centering
\includegraphics{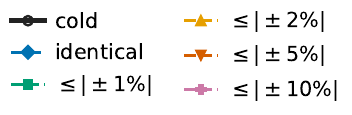}
\end{minipage}}
\caption{Cold and warm solves at $T{=}1$ ($k{=}50$ except at
$n{=}10000$, where $k{=}100$).
The upper block is \gpu{}: columns are the quadratic program and
the second-order cone program; rows are solve time and iteration
count.
The lower-left panel is the earlier GPU implementation
(SPO-GPU) of \cite{zhao2026spocompanion} on the
quadratic-program iteration row, and the legend on the right
applies to both blocks.
A solid segment and an open marker indicate a default-start solve; a dashed segment and a filled marker indicate a warm-start-enabled solve, refused on the SOCP columns (\Cref{sec:exp-warm}).
The cold curve is the unchanged problem with the warm-start off,
and the identical curve re-solves it.
The other curves perturb the original $\mu$ by at most
$1\%$, $2\%$, $5\%$, or $10\%$ (\Cref{sec:exp-warm}).
On the quadratic-program iteration panels, the warm-start \gpu{}
curves lie below the SPO-GPU curves, except at the $10\%$ probe
at $n{=}5000$, where \gpu{} needs $0.15$ iteration more ($10.25$
against $10.10$); \gpu{} also returns the identical re-solve from
the cache without an iteration.
The two measurements are separate sessions; timing comparisons use
the cold-solve columns of \Cref{tab:portfolio}.}
\label{fig:perf-fwd}
\end{figure*}

The ablations hold the starting point fixed; a rebalancing loop
varies the starting point.
A warm-start is used when the expected-return forecast changes
and the sparsity pattern does not.
The cold solve of \Cref{tab:portfolio} and the perturbed re-solves
reported here provide the comparison: the cold solve follows the
protocol of \Cref{sec:experiments} (a reused factorization for
\gpu{}, a fresh one for the baselines), and a warm solve uploads a
new $q$ perturbed by at most $10\%$ with the warm-start enabled;
when the screen refuses the cached candidate, the solve starts
from the default point on the reused factorization, so the
warm-start is off for that probe.
The cold-to-warm pair uses the same solver and the same rows.
On the QPs the warm solve also reuses the factorization built for
the cold solve.
\Cref{fig:perf-fwd} reports the cold solve together with the
default-policy perturbation sweep described next.

\Cref{fig:perf-fwd} compares a cold solve of \gpu{} with warm
solves that start from the cached solution of the same problem;
the ``identical'' curve re-solves it without perturbation and
returns from the cache without taking a Newton step, on both
families and at every size.
The other curves draw independent perturbations of the original $\mu$,
of relative magnitude at most $1\%$, $2\%$, $5\%$, or $10\%$;
the screen does not observe the magnitude, and the percentages
name the perturbations of this probe.
On the quadratic programs every perturbed warm solve stays below
the cold solve.
On the second-order cone programs the relative-infeasibility
score of the cached point---its scaled primal and dual residuals
on the new data---exceeds the $10^{-2}$ acceptance limit
for every perturbed probe, so the screen refuses the candidate and
the warm-start stays off; the only gain is the identical
re-solve, and every perturbed SOCP curve is a default-start solve
that nearly coincides with the cold solve, so the QP rows are
where the warm-start is exercised.
On the QPs the screen keeps every perturbed probe: the warm update of
\gpu{} averages $20.1$\,ms for the $\pm5\%$ probe at $n{=}5000$
and $51.9$\,ms at $n{=}10000$, against cold solves of $27.8$\,ms
and $66.7$\,ms in the same session, and across sizes the $\pm5\%$ warm time
is $0.59$ to $0.78$ of the cold time.
The lower panel of \Cref{fig:perf-fwd} repeats the
quadratic-program iteration row for the earlier GPU implementation
(SPO-GPU) of \cite{zhao2026spocompanion}; with the warm-start on,
\gpu{} stays below SPO-GPU except at the $10\%$ probe at
$n{=}5000$, where
\gpu{} needs $0.15$ iteration more ($10.25$ against $10.10$).
The cold and warm solves share the same sparsity pattern, so the
warm-start does not change the matrix that is factored.

Because the screen refuses every perturbed probe, the
second-order cone rows gain only on the identical re-solve: a
perturbed probe is a default-start solve on the cached
factorization, whose time is close to the cold time in the same
session ($17.0$ against $15.5$\,ms at $n{=}200$, $39.8$ against
$40.2$\,ms at $n{=}5000$, $92.9$ against $100.7$\,ms at
$n{=}10000$, at the $\pm1\%$ probe).
\Cref{fig:perf-fwd} follows this schedule.

\subsection{\diffsolver{} versus Other Differentiable Layers}
\label{sec:exp-diff}
\label{sec:exp-cvxlayer}

The preceding subsections time the forward solve; this one adds
the backward pass and compares the layer step with the other
reference differentiable layers---CVXPYLayers on the QP and SOCP
and Moreau's CPU and GPU layers---first in accuracy and then in
time.

\paragraph{Gradient accuracy.}
On every QP and SOCP row the gradients of \diffsolver{} and of
CVXPYLayers are collinear, with cosine at least $0.9999$
(\Cref{tab:cvxlayer-acc}), so the adjoint is validated against an
independent implementation.
A finite-difference check of the vector--Jacobian product at
$n{=}5000$ (\Cref{tab:gradtol}) shows that the remaining
magnitude error is an accuracy floor set by the forward solve:
tightening the tolerance from $10^{-8}$ to $10^{-12}$ moves the
cosine from $0.99996$ to $0.999999996$ at a cost of three
iterations, and a training loop that needs the gradient
magnitude, not only its direction, incurs that cost in the
forward solve.
Strictly active bounds contribute a zero VJP, which is the exact
derivative because strict complementarity holds there.

\begin{table}[t]
\centering
\caption{Layer accuracy with CVXPYLayers (driven by Clarabel)
as the benchmark, under the layer protocol of
\Cref{sec:experiments} on the canonical data of
\Cref{tab:portfolio}, $T{=}1$ (seed~42).
Relative error and cosine are on asset weights $x\in\R^n$ and on
$d\mu=-\partial L/\partial q$ restricted to those coordinates,
under one upstream gradient on the asset block.
}
\label{tab:cvxlayer-acc}
\footnotesize
\setlength{\tabcolsep}{2.2pt}
\resizebox{\columnwidth}{!}{%
\begin{tabular}{@{}llcccc@{}}
\toprule
Problem & Layer & $x$ rel.\ & $\cos x$ & $d\mu$ rel.\ & $\cos d\mu$ \\
\midrule
QP $n{=}500$ & \diffsolver{} & $8.0\times10^{-5}$ & $1.000$ & $6.4\times10^{-5}$ & $1.000000$ \\
QP $n{=}1000$ & \diffsolver{} & $4.5\times10^{-5}$ & $1.000$ & $9.9\times10^{-5}$ & $1.000000$ \\
QP $n{=}5000$ & \diffsolver{} & $9.8\times10^{-5}$ & $1.000$ & $8.3\times10^{-3}$ & $0.999966$ \\
SOCP $n{=}500$ & \diffsolver{} & $5.6\times10^{-5}$ & $1.000$ & $9.6\times10^{-3}$ & $0.999954$ \\
SOCP $n{=}1000$ & \diffsolver{} & $1.5\times10^{-5}$ & $1.000$ & $2.4\times10^{-3}$ & $0.999997$ \\
SOCP $n{=}5000$ & \diffsolver{} & $7.6\times10^{-6}$ & $1.000$ & $1.1\times10^{-2}$ & $0.999935$ \\
\bottomrule
\end{tabular}}
\end{table}

\begin{table}[!t]
\centering
\caption{VJP of $\mathbf{1}\transp x$ against finite differences on
the $n{=}5000$ QP as the forward tolerance tightens, warm-start
off, current canonical form, SM clock $1890$\,MHz. Here $x$ is the
full canonical primal vector, including auxiliary variables, and
the finite differences perturb interior $q$-coordinates of the
asset block. \emph{coords} is the number of those interior
coordinates the check compared, not an asset count.}
\label{tab:gradtol}
\small
\setlength{\tabcolsep}{5pt}
\begin{tabular}{@{}lcccc@{}}
\toprule
Tolerance & Iters & cosine & rel.\ magnitude & coords \\
\midrule
$10^{-8}$  & $12$ & $0.99996$    & $1.6{\times}10^{-2}$ & $8$ \\
$10^{-9}$  & $13$ & $0.9999994$  & $1.8{\times}10^{-3}$ & $8$ \\
$10^{-10}$ & $13$ & $0.9999994$  & $1.8{\times}10^{-3}$ & $8$ \\
$10^{-11}$ & $14$ & $0.99999999$ & $1.7{\times}10^{-4}$ & $8$ \\
$10^{-12}$ & $15$ & $0.999999996$& $9.0{\times}10^{-5}$ & $8$ \\
\bottomrule
\end{tabular}
\end{table}

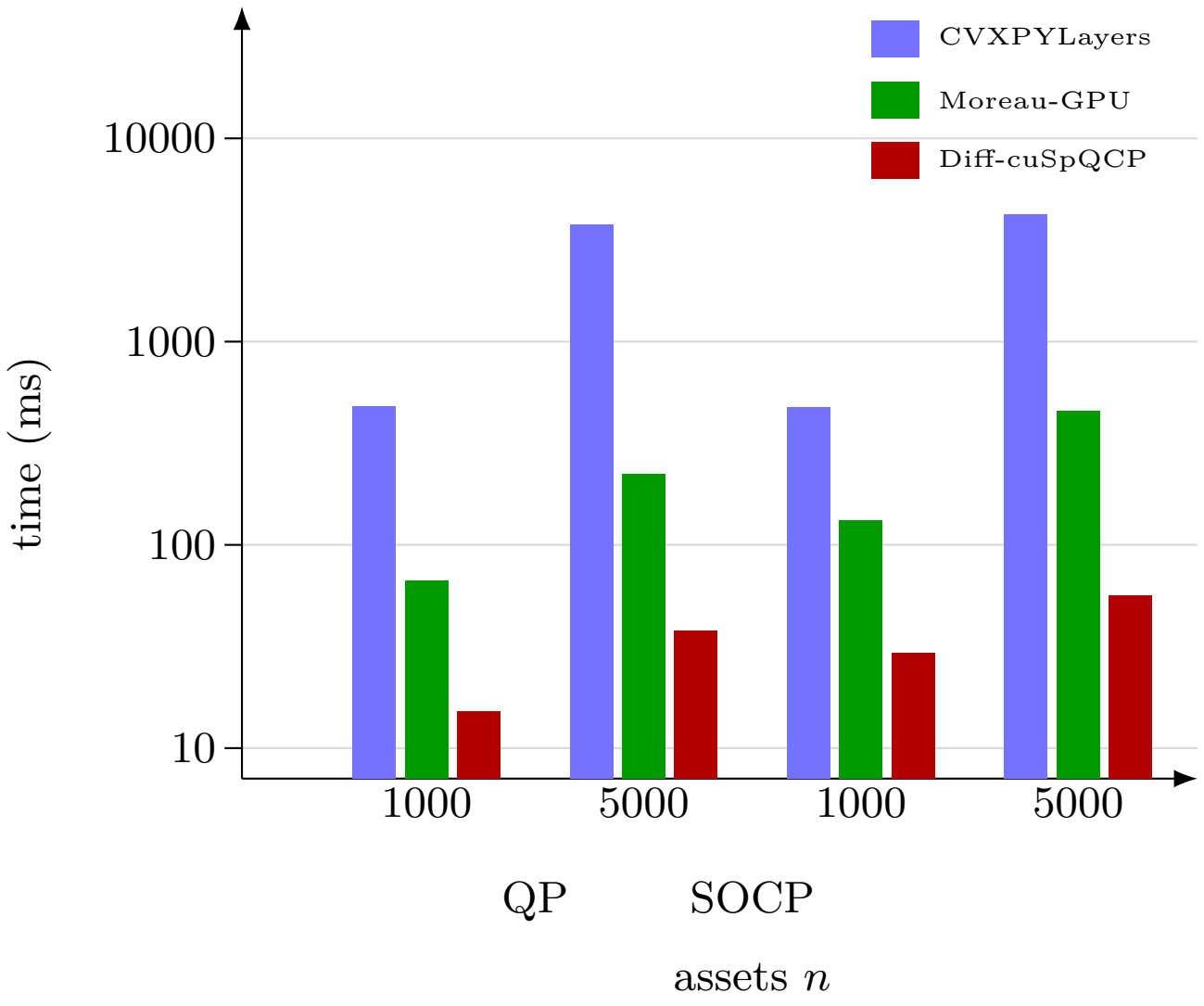
\begin{figure}[!tb]
\centering
\begin{tikzpicture}[x=1.55cm,y=1.45cm]
  \def\xmin{0.15}
  \def\xmax{4.55}
  \def\ymin{0.85}
  \def\ymax{4.65}
  \draw[gray!30] (\xmin,1) -- (\xmax,1);
  \draw[gray!30] (\xmin,2) -- (\xmax,2);
  \draw[gray!30] (\xmin,3) -- (\xmax,3);
  \draw[gray!30] (\xmin,4) -- (\xmax,4);
  \draw[-{Latex}] (\xmin,\ymin) -- (\xmax,\ymin);
  \draw[-{Latex}] (\xmin,\ymin) -- (\xmin,\ymax);
  \foreach \y/\lab in {1/10,2/100,3/1000,4/10000}
    \draw (\xmin,\y) -- ++(-0.08,0) node[left,font=\small,inner sep=1.5pt] {\lab};
  \foreach \x/\nlab in {1/1000,2/5000,3/1000,4/5000}
    \node[anchor=north,font=\small,inner sep=1pt] at (\x,\ymin-0.02) {$\nlab$};
  \node[anchor=north,font=\small,inner sep=1pt] at (1.5,\ymin-0.48) {QP};
  \node[anchor=north,font=\small,inner sep=1pt] at (2.5,\ymin-0.48) {SOCP};
  \node[anchor=north,font=\small,inner sep=1pt] at (2.5,\ymin-0.88) {assets $n$};
  \foreach \x/\hcvx/\hgpu/\hmgpu in {
      1/2.682/1.180/1.825,
      2/3.574/1.577/2.349,
      3/2.677/1.469/2.119,
      4/3.625/1.752/2.658} {
    \fill[blue!55] (\x-0.34,\ymin) rectangle (\x-0.14,\hcvx);
    \fill[green!60!black] (\x-0.10,\ymin) rectangle (\x+0.10,\hmgpu);
    \fill[red!70!black] (\x+0.14,\ymin) rectangle (\x+0.34,\hgpu);
  }
  \node[font=\small,rotate=90,inner sep=0.5pt] at (\xmin-0.98,2.45)
    {time (ms)};
  \fill[blue!55] (3.05,4.40) rectangle (3.27,4.58);
  \node[anchor=west,font=\tiny,inner sep=1pt] at (3.33,4.49) {CVXPYLayers};
  \fill[green!60!black] (3.05,4.10) rectangle (3.27,4.28);
  \node[anchor=west,font=\tiny,inner sep=1pt] at (3.33,4.19) {Moreau-GPU};
  \fill[red!70!black] (3.05,3.80) rectangle (3.27,3.98);
  \node[anchor=west,font=\tiny,inner sep=1pt] at (3.33,3.89) {\diffsolver{}};
\end{tikzpicture}
\caption{Mean forward-plus-backward time per layer evaluation, logarithmic
axis; the plotted sizes are $n{=}1000$ and $n{=}5000$. The blue bars are
CVXPYLayers on the QP and SOCP (a Clarabel forward solve plus its
differentiation adjoint); the green bars are Moreau's own
differentiable layer on the GPU (gradients enabled, $10^{-8}$ tolerances), timed in its own
measurement session on the layer instances; the red bars are \diffsolver{} from
\Cref{tab:cvxlayer-perf}.
All layers are constructed once, so canonicalization is excluded.
The \diffsolver{} times use the solver settings of the \gpu{} benchmark, with warm-start off; they are
non-first parameter updates, each re-solving after a fresh perturbation
of the expected return smaller than $\pm10\%$.}
\label{fig:exp-cvxlayer}
\end{figure}

\begin{table*}[!t]
\centering
\caption{Mean layer time (ms) over repeated evaluations, $T{=}1$, with the gradient comparison against the reference layer (\Cref{sec:exp-cvxlayer}). The instances are the canonical data of \Cref{tab:portfolio}. The CVXPYLayers forward call uses Clarabel. \diffsolver{} uses the solver settings of the \gpu{} benchmark, with warm-start off. The layer is constructed once and the first three solve--adjoint pairs are discarded; each timed evaluation then re-solves after a fresh random perturbation of the expected-return vector smaller than $\pm10\%$, applied through the pattern-preserving update, so the timed solves are non-first parameter updates. The entry is the mean of the eight fastest of twenty evaluations, in the run with the smallest median of three independent runs. Canonicalization is excluded. \emph{speedup}: (reference total)$/$ (\diffsolver{} total), the reference being CVXPYLayers. \emph{cosine} is the similarity of $\partial L/\partial\mu$ between \diffsolver{} and the reference on the same upstream gradient of the asset block. The CVXPYLayers total is a Clarabel forward solve inside the layer plus its differentiation adjoint, not the $95.5$\,ms Clarabel time in \Cref{tab:portfolio}.}
\label{tab:cvxlayer-perf}
\label{tab:diff}
\small
\setlength{\tabcolsep}{3pt}
\begin{tabular}{@{}llccccc@{}}
\toprule
Problem & Layer & Fwd & Bwd & Total & speedup & cosine \\
\midrule
QP $n{=}500$ & CVXPYLayers & 71.0 & 134.1 & 205.1 & --- & --- \\
QP $n{=}500$ & \diffsolver{} & 11.0 & 1.83 & 12.8 & $16{\times}$ & $1.000000$ \\
QP $n{=}1000$ & CVXPYLayers & 163.6 & 316.9 & 480.5 & --- & --- \\
QP $n{=}1000$ & \diffsolver{} & 13.1 & 2.02 & 15.2 & $32{\times}$ & $1.000000$ \\
QP $n{=}5000$ & CVXPYLayers & 1379 & 2371 & 3750 & --- & --- \\
QP $n{=}5000$ & \diffsolver{} & 32.8 & 5.03 & 37.8 & $99{\times}$ & $0.999966$ \\
SOCP $n{=}500$ & CVXPYLayers & 39.8 & 163.7 & 203.5 & --- & --- \\
SOCP $n{=}500$ & \diffsolver{} & 20.0 & 2.24 & 22.2 & $9.2{\times}$ & $0.999954$ \\
SOCP $n{=}1000$ & CVXPYLayers & 102.5 & 372.4 & 474.9 & --- & --- \\
SOCP $n{=}1000$ & \diffsolver{} & 26.8 & 2.70 & 29.5 & $16{\times}$ & $0.999997$ \\
SOCP $n{=}5000$ & CVXPYLayers & 1006 & 3207 & 4213 & --- & --- \\
SOCP $n{=}5000$ & \diffsolver{} & 49.6 & 6.94 & 56.5 & $75{\times}$ & $0.999935$ \\
\bottomrule
\end{tabular}
\end{table*}

\paragraph{Speed versus the other reference differentiable layers.}
\Cref{tab:cvxlayer-perf} and \Cref{fig:exp-cvxlayer} report the
layer-step times under the protocol of \Cref{sec:experiments}.
At $n{=}5000$ \diffsolver{} is $99\times$ faster than
CVXPYLayers on the QP ($37.8$\,ms against $3.75$\,s) and
$75\times$ faster on the SOCP ($56.5$\,ms against $4.21$\,s).
The largest speedup is on the backward pass: the CVXPYLayers
adjoint dominates its step---$2.37$\,s of the $3.75$\,s on the QP
at $n{=}5000$---whereas the \diffsolver{} adjoint in
\Cref{tab:cvxlayer-perf} takes $1.8$--$6.9$\,ms
(\Cref{eq:adjoint} and \Cref{sec:diff}).
That range is for calls after the first adjoint factorization.
The two-block pattern is solution-independent: every constraint
entry and the second-order border columns are assembled in every
state, so the analysis is reused across parameter updates and each
later call is a numeric refactorization and a solve.
The wrapper-free Moreau CPU layer, timed on the same data, takes
$3.6$--$62\times$ the \diffsolver{} step on the QP rows and
$2.7$--$51\times$ on the SOCP rows.
Against the Moreau-GPU totals of \Cref{fig:exp-cvxlayer},
\diffsolver{} is $4.4$--$8.1\times$ faster on every row at
$n{=}1000$ and $n{=}5000$, and the $8.1\times$ row is the SOCP at
$n{=}5000$.
On each of those rows the backward ratio exceeds the forward
ratio.
Those GPU ratios cross measurement sessions.
A training step at $5000$ assets drops from seconds on the CPU
references to tens of milliseconds on \diffsolver{}; the training
loop itself is not executed in these speed comparisons.

\subsection{Decision-Focused Fine-Tuning on a Multi-Factor Equity Universe}
\label{sec:exp-dfl}

\begin{figure*}[!t]
\centering
\includegraphics[width=\textwidth]{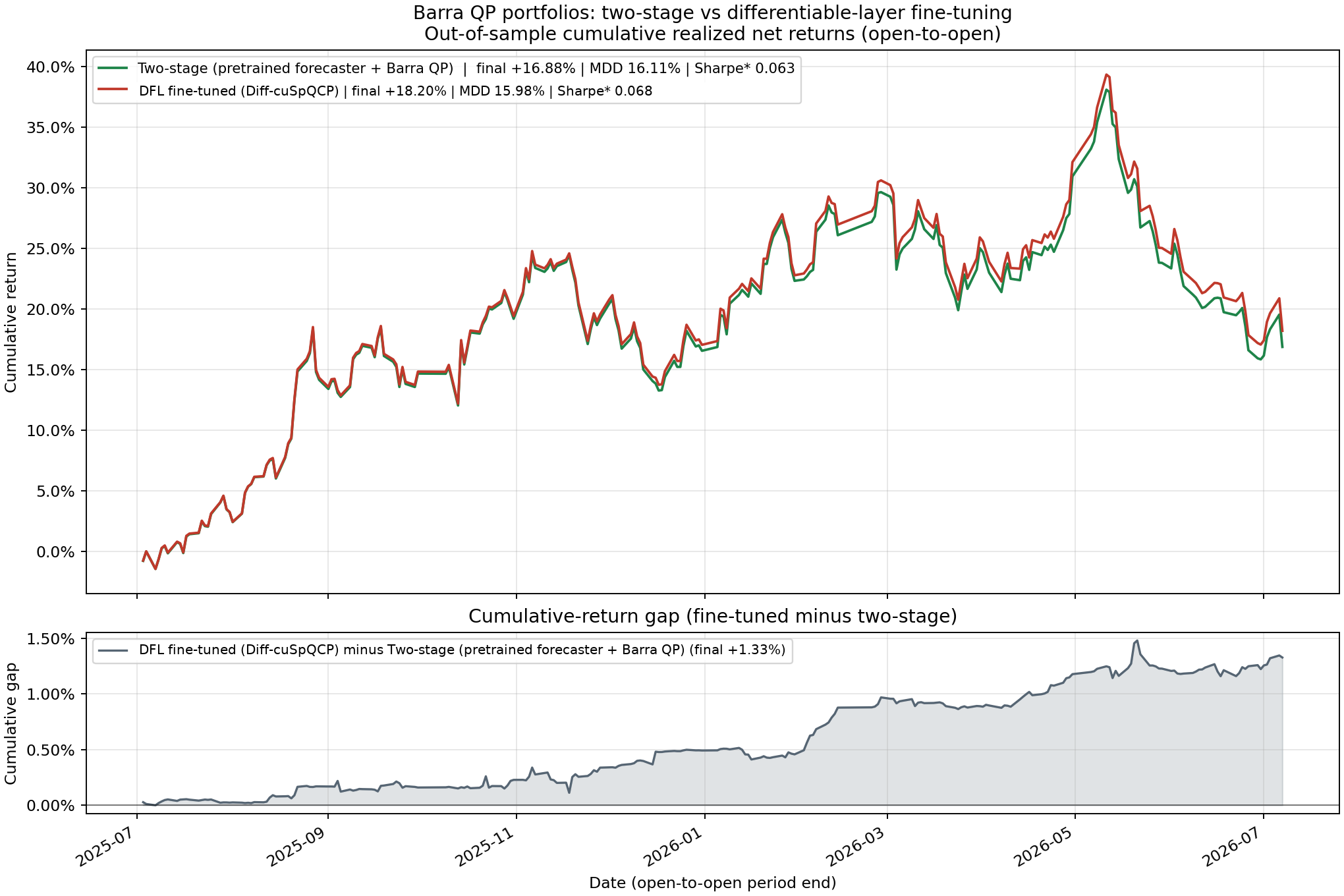}
\caption{Decision-focused fine-tuning on a multi-factor equity universe:
out-of-sample cumulative realized net returns (open-to-open,
after commission and stamp tax) for the $245$ decisions from
2025-07-01 to 2026-07-03, on $4955$ Chinese A-share stocks; each
decision earns the open-to-open return ending two sessions later,
so the return axis runs from 2025-07-03 to 2026-07-07.
Green: the two-stage baseline, a pretrained recurrent forecaster
followed by the forward-only factor-model (Barra) mean-variance QP.
Red: the same forecaster fine-tuned end-to-end through
\diffsolver{} under a decision-focused loss.
The lower panel is the cumulative-return gap, fine-tuned minus
two-stage. Sharpe$^*$ is the daily mean-to-standard-deviation
ratio of net returns, not annualized; MDD is the maximum
drawdown. The experimental conditions are given in
\Cref{sec:exp-dfl}.}
\label{fig:dfl-barra}
\end{figure*}

The comparisons above time isolated layer steps on synthetic
instances; this subsection executes the full training loop on
market data and measures the ex-post value of the decision
gradient.
The data are daily Chinese A-share records together with factor
exposures and covariances from a fundamental multi-factor risk
model ($10$ style, $28$ industry, and one country factor).
The universe retains the $4955$ stocks that pass a $50\%$
feature-coverage filter (from a universe capped at $5300$ stocks); the features use a
$20$-day lookback, cross-sectional normalization, missing-value
indicators, and price-limit masks.
The training window is 2021-01-15 to 2025-06-30; the test window
2025-07-01 to 2026-07-03 ($245$ trading days) is strictly out of
sample.
Each decision earns the open-to-open return ending two sessions
later, so the realized-return axis of \Cref{fig:dfl-barra} spans
2025-07-03 to 2026-07-07.
A recurrent forecaster (a bidirectional LSTM with attention
pooling, in the BachelierNet feature pipeline) predicts the
next-day open-to-open return and is pretrained for three epochs
(AdamW, learning rate $10^{-3}$, cosine schedule, batch $24$).
The two-stage baseline freezes this forecaster and solves the
daily portfolio program forward-only.
The fine-tuned run trains the same forecaster for three more
epochs through \diffsolver{} (RAdam, learning rate $10^{-5}$,
batch $16$, weight decay $10^{-4}$, gradient clipping at $1.0$),
under the weighted total training loss
$\tfrac{1}{6}\,L_{\mathrm{pred}}+\tfrac{1}{6}\,L_{\mathrm{dec}}
+\tfrac{1}{3}\,L_{\mathrm{cum}}+\tfrac{1}{6}\,L_{\mathrm{Sharpe}}
+\tfrac{1}{6}\,L_{\mathrm{VaR}}$:
masked prediction error, decision regret (the realized-return
factor-model objective, i.e.\ the decision loss $L$ of \Cref{sec:diff}),
negative cumulative net return, negative Sharpe
ratio, and the value-at-risk of net returns at quantile $0.08$,
with automatic loss scaling; \Cref{app:loss} defines each term
and its gradient path.
Both strategies share the same daily long-only mean-variance
program on the factor-model covariance: annual risk aversion
$\gamma=0.6$, a $5\%$ weight cap, commission of $3$\,bp per side
plus $5$\,bp stamp tax on sells, and a market-timing overlay that
cuts the target exposure to $0.5$ when the index is both below
its $20$-day moving average and in a drawdown deeper than $4\%$;
requiring both conditions avoids whipsaw de-risking on a single
signal.
The layer is \diffsolver{} at $10^{-7}$ gap and feasibility
tolerances, one order looser than the $10^{-8}$ benchmark
tolerance of \Cref{sec:experiments}, on the same RTX~A6000
platform.
No paired training run at $10^{-8}$ is reported.

\Cref{fig:dfl-barra} reports the cumulative realized net returns
over the test window.
The fine-tuned strategy ends at $+18.20\%$ against $+16.88\%$ for
the two-stage baseline, a gap of $1.32$ percentage points, with a
slightly smaller maximum drawdown ($15.98\%$ against $16.11\%$)
and a higher daily Sharpe ratio ($0.068$ against $0.063$,
annualized $\approx1.06$ against $0.99$).
We report this gap as evidence that the layer supports
end-to-end training on market data and can improve the downstream
decision, not as a claim of robust alpha.
The baseline freezes the pretrained forecaster, whereas the
fine-tuned run trains it for three more epochs through the layer;
the risk model, cost model, and trading rule are identical. The gap
therefore measures the effect of decision-focused fine-tuning
relative to a frozen forecaster, not the effect of the gradient
alone.

\section{Scope}
\label{sec:discussion}

\paragraph{Where the \gpu{} solve is faster.}
The cold-solve ranking is the one in \Cref{sec:exp-portfolio}.
The warm update is compared only with the cold solve of \gpu{}.
On the QPs the screen keeps every measured probe and each stays
below the cold solve.
On the SOCPs the relative-infeasibility score of the cached point
exceeds the acceptance limit for every perturbed probe, so the
screen refuses the candidate and the warm-start stays off; a
perturbed warm solve is therefore a default-start solve whose
time is close to the cold time (\Cref{sec:exp-warm}).
The refusal is specific to this build and to the benchmark
family, and is reported here as an observed behavior of the
current configuration rather than as a property of the algorithm.

\paragraph{Operational setting.}
A portfolio process forms each sparsity pattern once.
A forecast refresh enters as a new linear cost; a refresh that
also moves the current holdings, which enter the turnover rows,
rewrites the right-hand side without altering the pattern.
The cached point is screened in either case (\Cref{sec:warmstart}),
and the decision is reported with the solve.
Predict-then-optimize training calls \diffsolver{} on the same
pattern.
The model may be written in CVXPY and canonicalized once, after
which every rebalance and every training step is a native solve.
The timing protocols do not measure the ex-post performance of a
trained signal; \Cref{sec:exp-dfl} measures it on market data.

\paragraph{Limitations.}
All timings were taken on one synthetic family.
The cold and warm calls are reported separately
(\Cref{sec:exp-rules}).
The sequential cold-solve columns reuse a symbolic factorization;
the first-solve column includes setup and ordering and is the
like-for-like comparison against solvers that rebuild on every
call.
On $T{=}1$ the turnover penalty is the constant $c$, the
quadratic-program exposure box is expressed in the units of the
random loadings, and the second-order cone program differs from
the quadratic program in risk form, as stated in
\Cref{sec:portfolio-layer}.
The screen's limits are empirical: they were set on this family,
and a family with a different risk scale can cross them at a
different size.
The finite-difference check of \Cref{sec:exp-diff} is an incomplete
validation of the adjoint: at a degenerate active bound the layer
returns one element of the Clarke generalized Jacobian, whose
magnitude is not reliable when two bounds of one variable are
nearly active together (\Cref{sec:diff}).
The adjoint is checked against CVXPYLayers, whose forward call uses
Clarabel (\Cref{sec:exp-cvxlayer}).
Direct updates of $\dataP$ and $\dataA$ are disabled
(\Cref{sec:gpu-dpp}); the supported $\dataA$ path permutes the
numerical values before uploading them.
A multi-GPU split is left to future work, and every \gpu{} timing
was taken on one RTX~A6000.
The CuClarabel timings are cold solves under the protocol of
\Cref{sec:experiments}, on the same machine and the same
cuDSS~0.8.0.
\Cref{sec:exp-portfolio} records that the measured ablations do not
account for the cold-solve gap against CuClarabel.
The warm-start is not part of that gap, because the \gpu{} cold
solve has the warm-start off (\Cref{sec:exp-warm}).

\section{Conclusion}
\label{sec:conclusion}

\gpu{} is a GPU-based interior-point solver for the parametric
quadratic cone programs that a quantitative portfolio process
re-solves at each refresh of the expected-return forecast.
\gpu{} is based on the strongly monotone central-path theory of
\cite{cummins2026strongly}, in a predictor--corrector template
shared with Clarabel; it evaluates a
$\kappa$-explicit linearized surrogate of the Josephy--Newton step,
and implements its setup path and surrounding kernels for the GPU.
The HSD loop runs on the host or on the device; on the device
path these execute on the device, one numeric factorization serves
the predictor, the corrector, and a constant linear system, and
only the per-iteration scalar reductions return to the host.
\diffsolver{} is the differentiable layer on \gpu{}.
The layer returns the implicit gradient of the forward solution through
a separate unsymmetric adjoint factorization, rather than through
the factorization used by the forward solve.
Where the cone projection is differentiable, the adjoint is the
implicit derivative of the KKT conditions.
A cached point is admitted only when its residual score passes an
empirical limit; the limits are specific to this family and
\Cref{app:warm} states them.
Where the cone projection is not differentiable, the layer returns
one element of the Clarke generalized Jacobian (\Cref{sec:diff}).

The paper reports three protocols, each timing a different
call: an unchanged instance with warm-start off, a warm update of
a perturbed cost, and a layer step.
Under the first protocol, \gpu{} solved the $5000$-asset
quadratic program in $24.1$\,ms, against $95.5$\,ms in Clarabel
and $90.9$\,ms in single-thread Gurobi.
On this family, at the $10^{-8}$ tolerance, the sequential cold
solve of \gpu{} was faster than every other solver in the
comparison on the single-period QPs and SOCPs from $n{=}1000$
through $n{=}10000$, and on every multi-period QP and SOCP row.
Every sequential cell reached the tolerance on all ten solves.
Moreau-GPU is the closest of the other GPU solvers, and the \gpu{}
solve is still more than twice as fast at $n{=}10000$.
The timed problems are this factor-model QP and SOCP; other cone
families are not in the tables.
Under the second protocol, on the quadratic programs, the screened
warm-start completed a $\pm5\%$ perturbed update in $20.1$\,ms at
$5000$ assets and $51.9$\,ms at $10{,}000$ assets, against cold
solves of $27.8$\,ms and $66.7$\,ms in the same session.
The other solvers are not in this comparison: they repeat the
unchanged problem and do not take this warm step.
Under the layer protocol, one step at $5000$ assets is almost two
orders of magnitude shorter than the CVXPYLayers step
($37.8$\,ms for \diffsolver{} against $3.75$\,s for CVXPYLayers
on the quadratic program) (\Cref{sec:exp-cvxlayer}).
A $5000$-asset rebalance on an already-built factorization and a
training step at the same size both take tens of milliseconds,
compared with seconds for CVXPYLayers.
On the quadratic programs the screened warm-start is faster than the
cold solve at every measured size; on the second-order cone programs
the screen of \Cref{sec:warmstart} refuses the cached point in this
build, so those warm solves are close to the cold solve
(\Cref{sec:exp-warm}).
Every timing in this paper was measured on one NVIDIA
RTX~A6000 (\Cref{sec:experiments}).
The end-to-end run of \Cref{sec:exp-dfl} uses a $10^{-7}$ tolerance
on one market-data window and is a usability check, not a second
performance ranking.
Broader benchmark coverage on newer devices is planned as future
work.

\section*{Acknowledgments}
\label{sec:acknowledgments}

We thank Yuwen Chen, Yan Zaretskiy, and Ji Shi for their guidance
and help in building the previous version of the optimizer.

\section*{Use of AI Tools}
\label{sec:ai-tools}

The authors used the Kimi-3 model in Cursor to assist with
drafting, editing, and polishing the manuscript.
The authors reviewed all content and take full responsibility
for that content.

\setlength{\bibsep}{0pt plus 0.3ex}
\bibliographystyle{IEEEtran}
\bibliography{refs}

\onecolumn
\appendix
\section{Theoretical Clarifications}
\label{app:theory}

\subsection{The Warm-Start Screen}
\label{app:warm}

The build reports the warm-start decision with every solve.
Two warm-start constructions coexist.
The non-HSD path uses the three-floor rule of \Cref{sec:warmstart},
which selects its candidate with a proximity score, a
residual-based variant of $\eta_\mu$.
The benchmarked QP and SOCP rows run the HSD loop
(\Cref{sec:experiments}).
Its acceptance screen uses the cached point's relative
infeasibility on the new data,
\begin{equation}
\label{eq:wscore}
\mathrm{score}=\max\Bigl\{
\frac{\|Ax^\star+s^\star-b'\|_\infty}{1+\sigma_p},\;
\frac{\|Px^\star+\dataA\transp y^\star+q'\|_\infty}{1+\sigma_d}
\Bigr\},
\end{equation}
evaluated in the user's coordinates at $\tau=1$, where $q'$ and
$b'$ are the updated cost and right-hand side and the stopping-test
scales are
\[
\sigma_p=\max_j\max\{|(Ax^\star)_j|,|s^\star_j|,|\datab'_j|\},
\qquad
\sigma_d=\max_i\max\{|(Px^\star)_i|,|(\dataA\transp y^\star)_i|,|\dataq'_i|\}.
\]
The screen asks how far the candidate is from satisfying the new
data, not how close it is to the new optimum, and it is applied
before the $10^{-4}$ interior floor.
The QP configuration leaves the HSD score limit at its default
$1$, so every $\pm10\%$ probe passes; the SOCP configuration sets
the limit to $10^{-2}$, so every perturbed probe is refused.
An identical re-solve returns from the cache with zero Newton
steps and passes.
On the benchmarked family the screen keeps every perturbed probe on
the quadratic programs and refuses every perturbed probe on the
second-order cone programs (\Cref{sec:exp-warm}): a $\pm5\%$ cost
perturbation moves the relative dual residual of the cached point
to about $5\%$ of the data scale, which is above $10^{-2}$.
The limits are specific to this family and require recalibration
elsewhere.
The floor-and-select rule and its error-bound motivation are those
of \cite{cummins2026strongly}; the smoothing operator of
\cite{chen2025warmstart}, its cap, and the amplification bound are
not part of this build (\Cref{sec:warmstart}).

\subsection{Training Loss of the Decision-Focused Study}
\label{app:loss}

This subsection defines the five terms of the weighted training
loss of \Cref{sec:exp-dfl}. Write $r_t$ for the realized
open-to-open return earned by the decision of day $t$, net of
commission and stamp tax, and take the window to be the training
batch.
\begin{itemize}[leftmargin=1.4em,itemsep=0.2em]
\item $L_{\mathrm{pred}}$, the masked prediction error: the
      forecaster's error on the next-day open-to-open return,
      evaluated only on entries that pass the price-limit mask.
      It acts directly on the forecast, not through the layer,
      and anchors prediction quality during fine-tuning.
\item $L_{\mathrm{dec}}$, the decision regret: the daily
      factor-model objective evaluated with the realized return
      in place of the forecast,
      \[
      L_{\mathrm{dec}}=-r_t\transp x_t
      +\gamma\bigl(y_t\transp\Omega y_t+x_t\transp D x_t\bigr)
      +\mathrm{cost}(x_t,x_{t-1}),
      \]
      where the risk term is the factor risk of
      \eqref{eq:factorrisk} and $\mathrm{cost}$ is the commission
      and stamp tax of \Cref{sec:exp-dfl}. This is the decision
      loss $L$ of \Cref{sec:diff} evaluated ex post.
\item $L_{\mathrm{cum}}$, the negative cumulative net return
      over the window,
      $L_{\mathrm{cum}}=-\bigl[\prod_t(1+r_t)-1\bigr]$.
\item $L_{\mathrm{Sharpe}}$, the negative Sharpe ratio of the
      window's net returns,
      $L_{\mathrm{Sharpe}}=-(\bar r-r_f)/(\sigma_r+\varepsilon)$,
      with zero risk-free rate $r_f$ and a small denominator
      guard $\varepsilon$.
\item $L_{\mathrm{VaR}}$, the negative empirical $0.08$-quantile
      of the window's net returns,
      $L_{\mathrm{VaR}}=-Q_{0.08}(\{r_t\})$; minimizing it raises
      the left tail of the return distribution.
\end{itemize}
The three outcome losses $L_{\mathrm{cum}}$, $L_{\mathrm{Sharpe}}$,
and $L_{\mathrm{VaR}}$ follow the loss forms of DeepDow
\cite{krepl2020deepdow} (cumulative return, Sharpe ratio, and
quantile), which trains
allocation networks end-to-end on financial outcomes rather than
forecast error.
Together with $L_{\mathrm{dec}}$ they act on the weights
$x(\mu)$ and therefore backpropagate through the \diffsolver{}
adjoint; only $L_{\mathrm{pred}}$ bypasses the layer.
The weights sum to one and are fixed as in \Cref{sec:exp-dfl};
automatic loss scaling is the dynamic loss scaling of
mixed-precision training.

\end{document}